Accessibility Statement: a webpage version of this paper is available. This PDF is WCAG2.1AA compliant and can be read with the latest version of NVDA.

# The multi–time hard–edge Pearcey kernel with inliers

Jeffrey Kuan
THE Ohio State University

December 11, 2026

**Abstract**

We define a new correlation kernel, which is the multi–time kernel for the hard–edge Pearcey process with inliers. We prove that this determinantal point process occurs as a hard–edge asymptotic limit of two models: non–intersecting squared Bessel paths and the Jacobi growth process. An interesting feature is that some initial conditions of the Jacobi growth process survive in the asymptotics.

As $\tau \to +\infty$, with the inlier parameter scaled appropriately, this kernel degenerates to a special case of the extended Airy kernel with parameters of Borodin and Péché. This answers a case of an open problem of Forrester and Liu, and extends it to several times and to inliers.

## 1 Introduction

Certain processes display *universality*, meaning they appear as the asymptotic limit of several seemingly unrelated models. For determinantal point processes, the law of the process can be written in terms of determinants of a correlation kernel. Two previous papers [9, 10] find that the multi–time hard–edge Pearcey kernel occurs in the asymptotic limit of both an interacting particle system in two dimensions, and in non–intersecting squared Bessel paths. The asymptotic limit occurs near the hard edge, as shown in the image below. For the interacting particle systems, the initial condition is densely packed; for the non–intersecting squared Bessel paths, they are bridges, not in the sense of a Taylor Swift bridge, but in the sense that the initial and ending points are fixed. These are visualized in Figure 1.

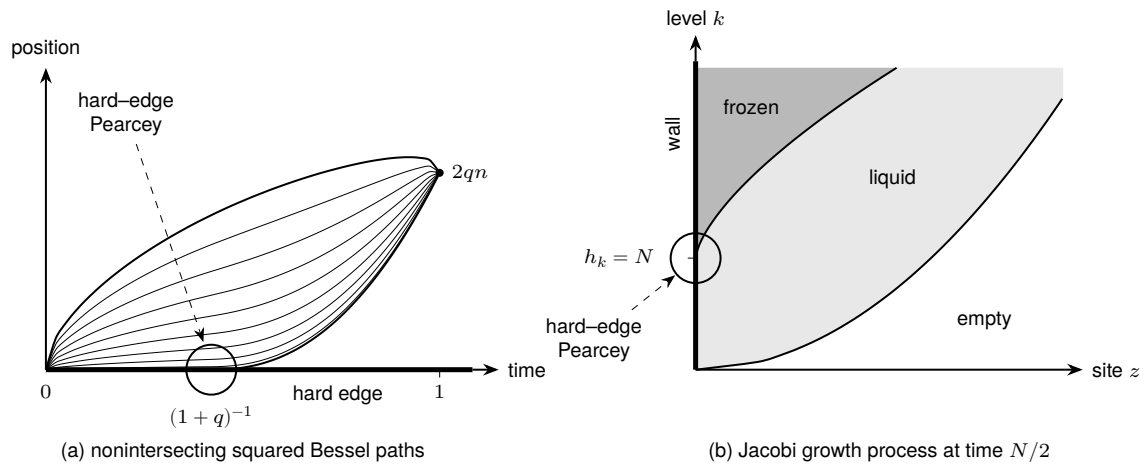

Figure 1: The scaling of the nonintersecting squared Bessel paths and the Jacobi growth process

A special case of the non–intersecting squared Bessel paths is the Wishart ensemble. In this setting, the authors of [13] consider the hard-edge limit of a non-central Wishart ensemble with inliers (although in that context they call it outliers). There is a deterministic source which has $r$ small eigenvalues. Returning to non–intersecting squared Bessel paths, this is the situation when $r$ of the paths end at a point near the boundary. When $r = 0$ and for fixed time, their correlation kernel matches that of [9, 10] (in the previous paragraph).

With those two approaches, one would expect that a multi–time hard–edge Pearcey kernel with inliers appears in the limit of both the interacting particle system and the non–intersecting squared Bessel process with inliers. Indeed, we prove this to be the case. For the interacting particle system, one considers an initial condition where the particles are randomly distributed at most distance $r$ lattice sites from the densely packed initial condition. Somewhat interestingly, the initial conditions affect the large–time asymptotics. Although the methods are standard, I hope the reader does not think “I’m so boring and I’m so rude” for posting this paper.

Finally, we show that this new kernel converges to a special case of a kernel in [8], when the time and inlier parameter are taken to infinity together. Intuitively, this means the system evolves long enough that it no longer feels the hard edge boundary. This resolves a case of an open problem posed in [13].

The kernel $L^{\alpha,r,\gamma'}$ arises as a scaling limit of two finite systems and contains several known kernels as special cases, as shown below in Figure 2. A dashed arrow is a scaling limit proved in this paper. A solid arrow points from a kernel to a special case of it.

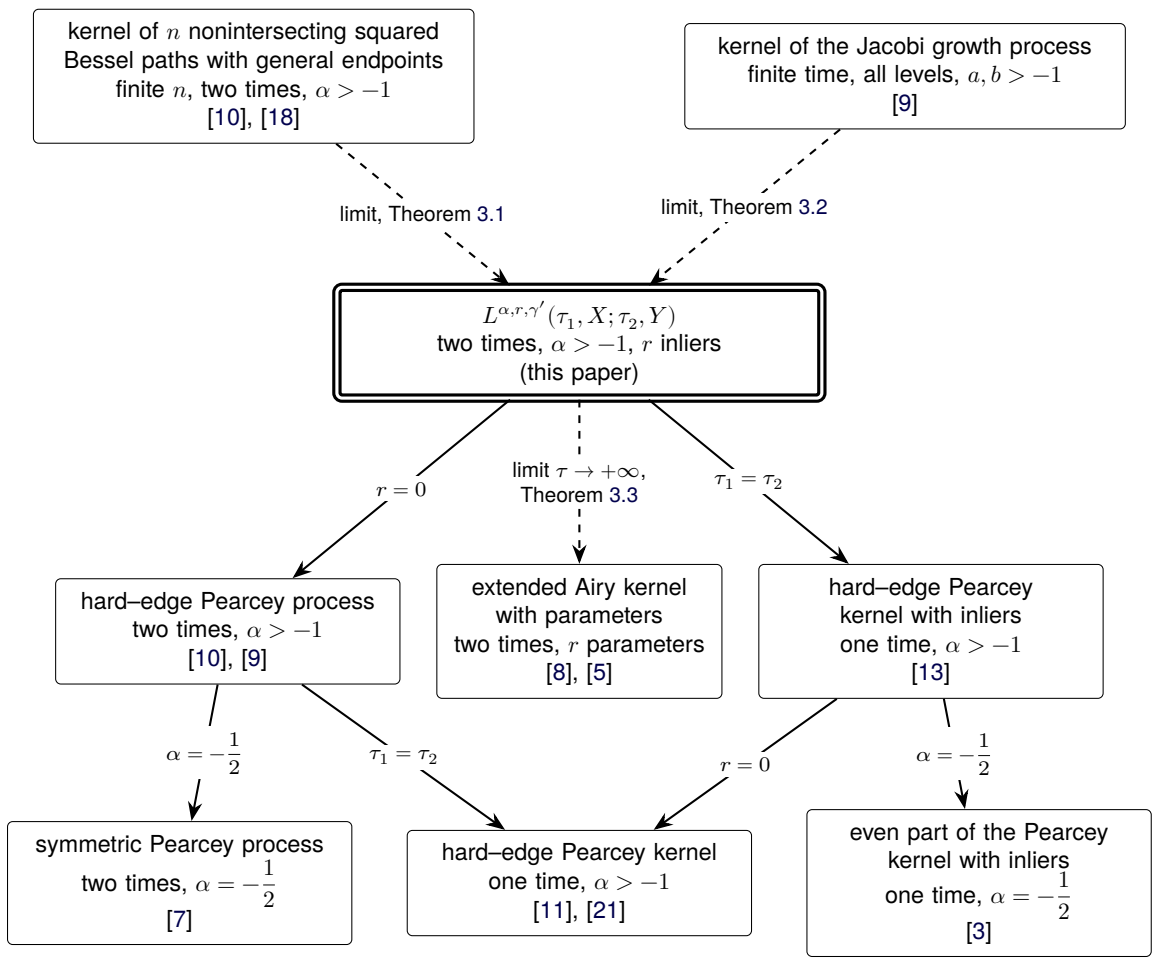

Figure 2: A flowchart showing the various papers and models.

## AI Transparency Statement

The research ideas for this paper were developed with the aid of Claude Fable 5.1 , 5.2, and Opus 5.5. The author then rewrote the paper with their writing style, although Claude was still used for some LaTeX, such as in TikZ and drafting alternative text. In order to help convince the reader that I am not mindlessly posting AI slop, I have included several pop music references that are somewhat unique to my own personality. The eventual journal submission will not contain these references, since journals are more professional than, for example, Vanity Fair.

## Acknowledgements

I would like to thank Bálint Vető for pointing out the concrete connection to the BBP kernel, after reading an earlier version of this paper. I would also like to thank the Ximera Foundation for financial support, via the Department of Education grant. Additionally, I would like to thank “Female Rage: The Musical” by Taylor Swift for helping me through difficult times, and ultimately keeping me in academia.

# 2 Definitions and Background

## 2.1 Nonintersecting Squared Bessel Paths

Fix $\alpha > -1$. Define

$$p_t^{\alpha}(x, y) = \frac{1}{2t} \left( \frac{y}{x} \right)^{\alpha/2} e^{-(x+y)/(2t)} I_{\alpha} \left( \frac{\sqrt{xy}}{t} \right),$$

which is the transition density of the squared Bessel process. Here, $I_{\alpha}$ is the modified Bessel function of the first kind, defined by

$$I_{\alpha}(z) = \sum_{k=0}^{\infty} \frac{(z/2)^{2k+\alpha}}{k! \Gamma(k + \alpha + 1)}$$

We will also define the usual Bessel function $\mathcal{J}_{\alpha}$ of the first kind:

$$\mathcal{J}_{\alpha}(v) = \sum_{k=0}^{\infty} \frac{(-1)^k (v/2)^{2k+\alpha}}{k! \, \Gamma(k + \alpha + 1)}$$

for $v > 0$.

The kernel below also involves $p_t^{\alpha}(x, y)$ at a negative time and with a negative first argument. This is not a transition density: it is the formula above, continued analytically. Explicitly, for $\tau > 0$, $w < 0$ and $y > 0$ we set

$$p_{-\tau}^{\alpha}(w, y) = -\frac{e^{-\mathbf{i}\alpha\pi}}{2\tau} \left( \frac{y}{|w|} \right)^{\alpha/2} e^{(w+y)/(2\tau)} \mathcal{J}_{\alpha} \left( \frac{\sqrt{|w|y}}{\tau} \right).$$

This is the continuation used in [10, equation (5.5)], where it arises from an identity of Chapman–Kolmogorov type for negative time spans. Note that $p_{-\tau}^{\alpha}(w, y) \, w^{\alpha}$ is real when $w^{\alpha} = e^{\mathbf{i}\alpha\pi} |w|^{\alpha}$.

Consider $n$ such paths on a time interval $[0, 1]$, starting at 0 and ending at $b_1, \ldots, b_n$, conditioned not to intersect. (In contrast, to say, a red path and a blue path along a line which intersect to form a purple circle). Nonintersecting squared Bessel paths were studied by means of multiple orthogonal polynomials in [20, 21]. In [10], they prove that this process is determinantal with correlation kernel given by the double contour integral

$$\begin{aligned} K_n^{\mathsf{P}}(s, x; t, y) = {} & -p_{t-s}^{\alpha}(x, y) \mathbf{1}_{t>s} \\ & - \frac{1}{2\pi \mathbf{i}} \int_{-\infty}^{0} dw \int_{\Gamma_z} dz \; p_{t-1}^{\alpha}(w, y) p_{1-s}^{\alpha}(x, z) \left( \frac{w}{z} \right)^{\alpha} \exp \left( \frac{z - w}{2} \right) \frac{1}{w - z} \prod_{j=1}^{n} \frac{w - b_j}{z - b_j} \end{aligned} \tag{1}$$

where the $z$-contour $\Gamma_z$ is a counterclockwise loop surrounding the points $b_1, \ldots, b_n$ and being disjoint from the $w$-contour $(-\infty, 0]$. The branch cut for $(w/z)^{\alpha}$ is not me making a really deep cut, but rather is defined by $w^{\alpha} = e^{\mathbf{i}\alpha\pi} |w|^{\alpha}$ and along the contour $\Gamma_z$, we use the extension of $z^{-\alpha}$ from the positive real axis.

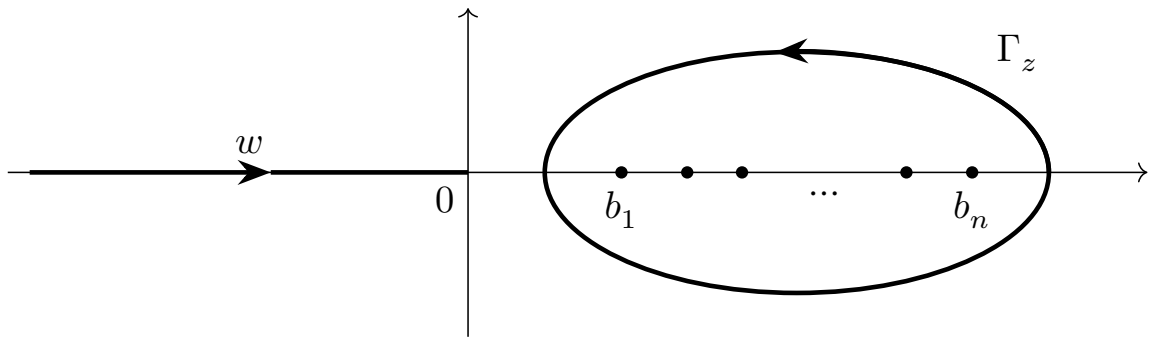

Figure 3: The contour integrals in (1).

The authors of [10, Definition 2.19] take a scaling limit where all the starting points are $0$ and the endpoints are equal to $b = 2qn$ with a free parameter $q \in (0, \infty)$, and we rescale time and space variables $t$ and $y$ as (this corrects a minor typo in the arXiv version of their paper)

$$\frac{1}{1+q} + \frac{q}{(1+q)^2} t n^{-1/2}, \qquad \frac{2q}{(1+q)^2} y n^{-1/2} \tag{2}$$

respectively. Then the rescaled kernel becomes

$$\begin{aligned}
&\frac{2q}{(1+q)^2 n^{1/2}} K_n^{\mathsf{P}} \left( \frac{1}{1+q} + \frac{q}{(1+q)^2} s n^{-1/2}, \frac{2q}{(1+q)^2} x n^{-1/2}; \frac{1}{1+q} + \frac{q}{(1+q)^2} t n^{-1/2}, \frac{2q}{(1+q)^2} y n^{-1/2} \right) \\
&\quad = - p_{\frac{t-s}{2}}(x, y) \mathbf{1}_{t>s} \\
&\qquad - \left( \frac{y}{x} \right)^{\alpha/2} \frac{1}{4q\sqrt{n}\pi \mathbf{i}} \int_{\Gamma} dz \int_{-\infty}^{0} dw \left( \frac{w}{z} \right)^{\alpha/2} \exp \left( \frac{w + \frac{2qy}{(1+q)^2\sqrt{n}}}{\frac{2q}{1+q} - \frac{2qt}{(1+q)^2\sqrt{n}}} - \frac{\frac{2qx}{(1+q)^2\sqrt{n}} + z}{\frac{2q}{1+q} - \frac{2qs}{(1+q)^2\sqrt{n}}} \right) \\
&\qquad \times I_\alpha \left( -2 \sqrt{w \frac{y}{2q\sqrt{n}}} (1 + \mathcal{O}(n^{-1/2})) \right) I_\alpha \left( 2 \sqrt{\frac{x}{2q\sqrt{n}} z} (1 + \mathcal{O}(n^{-1/2})) \right) \\
&\qquad \times \exp \left( \frac{z-w}{2} \right) \left( \frac{1 - \frac{w}{2qn}}{1 - \frac{z}{2qn}} \right)^n \frac{1}{z-w} + \mathcal{O}(n^{-1/2}).
\end{aligned} \tag{3}$$

## 2.2 Wishart Matrices

For this subsection, let $\alpha$ be a non–negative integer. Let $N = n, M = n + \alpha$, and let $G$ be an $N \times M$ matrix with i.i.d. standard complex Gaussian entries, with $\mathbb{E}\left|G_{jk}\right|^2 = 1$. Let $\Xi$ be a fixed $N \times M$ matrix with singular values $\zeta_1, \ldots, \zeta_N$, and define $Y = \Xi + \sigma G$. The eigenvalues $x_1, \ldots, x_N$ of the product $YY^*$ have joint density

$$\frac{1}{Z} \Delta(x) \prod_{k=1}^{N} x_k^{\alpha/2} e^{-x_k/\sigma^2} \det \left[ I_\alpha \left( \frac{2\zeta_j \sqrt{x_k}}{\sigma^2} \right) \right]_{j,k=1}^{N}$$

where $Z$ is a normalization constant and $\Delta(x)$ is the Vandermonde determinant defined by $\Delta(x) = \prod\limits_{1 \le i < j \le N} (x_j - x_i)$. The formula holds for distinct $\zeta_j$ and is still valid in the usual confluent limit. The formula goes back to [6, 15].

The nonintersecting squared Bessel paths are the eigenvalues of a matrix–valued process: for integer $\alpha$, they are the eigenvalues of the Laguerre process [19], conditioned on its value at time $1$; see also the introduction of [10]. At a fixed time $t \in (0, 1)$ this reduces to the ensemble above: comparing the Karlin–McGregor density [17] of the paths from $0$ to $b_1, \ldots, b_n$ with the density above shows that the positions at time $t$ are distributed as the eigenvalues of $YY^*$ with

$$\sigma^2 = 2t(1-t), \qquad \zeta_j = t\sqrt{b_j}.$$

In particular, the $r$ inliers ending at $\gamma\sqrt{n}$ correspond to $r$ small singular values of the source, which is the setting of [13].

## 2.3 Interacting Particle Systems

Fix $a, b > -1$. The Jacobi polynomial $J_n^{(a,b)}(x)$ is a degree $n$ polynomial, and they are orthogonal with respect to the weight $(1-x)^a(1+x)^b$, in the sense that

$$\int_{-1}^{1} J_m^{(a,b)}(x) J_n^{(a,b)}(x)(1-x)^a(1+x)^b dx = 0 \quad (m \neq n), \qquad J_n^{(a,b)}(1) = \binom{n+a}{n}.$$

The Jacobi growth process is an interacting particle system on $\mathbb{Z}_{\geq 0} \times \mathbb{Z}_+$. At each horizontal level $\mathbb{Z}_{\geq 0} \times \{k\}$, there are exactly $\lfloor \dfrac{k+1}{2} \rfloor$ particles; in other words, the number of particles at the horizontal levels are $1, 1, 2, 2, 3, 3, 4, ....$ Let $z_1^{(k)} < ... < z_{\lfloor \frac{k+1}{2} \rfloor}^{(k)}$ denote the locations of the particles on the k–th horizontal level. The particles on adjacent levels interlace. For $m \geq 1$, levels $2m-1$ and $2m$ both have $m$ particles, and

$$z_1^{(2m-1)} \leq z_1^{(2m)} < z_2^{(2m-1)} \leq z_2^{(2m)} < \cdots < z_m^{(2m-1)} \leq z_m^{(2m)},$$

while level $2m+1$ has $m+1$ particles, and

$$z_1^{(2m+1)} \leq z_1^{(2m)} < z_2^{(2m+1)} \leq z_2^{(2m)} < \cdots \leq z_m^{(2m)} < z_{m+1}^{(2m+1)}.$$

On odd levels, the jump rates are the coefficients in the three–term recurrence for the polynomials $J_z^{(a,b)}(x)/J_z^{(a,b)}(1)$; on even levels the same two functions appear with the roles of left and right exchanged and a shift by one site, $L_k(z) = R_{k-1}(z)$ and $R_k(z) = L_{k-1}(z+1)$ for even $k$. We can express this in symbols as well. A particle at site $z$ on level $k$ attempts to jump to $z+1$ at rate $R_k(z)$ and to $z-1$ at rate $L_k(z)$, where for odd $k$

$$R_k(z) = \frac{2(z+a+b+1)(z+a+1)}{(2z+a+b+1)(2z+a+b+2)}, \qquad L_k(z) = \frac{2z(z+b)}{(2z+a+b)(2z+a+b+1)},$$

and for even $k$

$$R_k(z) = \frac{2(z+1)(z+b+1)}{(2z+a+b+2)(2z+a+b+3)}, \qquad L_k(z) = \frac{2(z+a+b+1)(z+a+1)}{(2z+a+b+1)(2z+a+b+2)},$$

with $L_k(0) = 0$ for all $k$. When $z = 0$ and $k$ is odd, $R_k(0)$ is read as $\dfrac{2(a+1)}{a+b+2}$. Each particle attempts to jump one step to the left or to the right, at rates depending on its position and on the parity of its level. Particles on lower levels take priority over particles on higher levels. If a jump would break the interlacing with the level below, then the jump is blocked and nothing happens. Otherwise the particle jumps, and if this breaks the interlacing with the level above, then the particle on the level above which is in the way is pushed one step in the same direction. The pushed particle may in turn push a particle on the next level up, so a single jump may move one particle on each of several consecutive levels. A particle at the wall does not jump to the left.

The transition matrices of this process can be written in terms of a determinant; for some initial conditions, the entire process is additionally a determinantal point process.

For a function $\psi$ on $[-1, 1]$ with $\psi(1) = 1$, Cerenzia and Kuan [9, Section 4 and equation (29)] define a signed measure $P^\psi$ on interlacing particle configurations on the first $k$ levels, for every $k$. It is determined by two properties:

- the distribution of level $k$ is given by an explicit determinant formula $P_k^\psi$ [9, equation (19)];
- conditionally on level $k$, the configuration on the levels below is distributed according to the cotransition probabilities of [9, Section 4], which do not depend on $\psi$.

These measures are consistent as $k$ varies, so they define a signed measure on configurations on all levels. When $\psi \equiv 1$, this is the densely packed configuration. The Jacobi growth process acts on these measures in a simple way: if the initial condition has distribution $P^{\psi}$, then at time $T$ the configuration has distribution $P^{\psi \cdot \psi_T}$, where $\psi_T(x) = e^{T(x-1)}$ [9, equation (30)].

**Definition 2.1.** Fix an integer $r \geq 0$ and $\eta_1, \ldots, \eta_r < -1$. The *initial condition with inliers at* $\eta_1, \ldots, \eta_r$ is the random configuration with distribution $P^{\psi_0}$, where

$$\psi_0(x) = \prod_{\ell=1}^{r} \frac{x - \eta_\ell}{1 - \eta_\ell}.$$

By Proposition 3.1 below, $P^{\psi_0}$ is a probability measure. For $r = 0$ this is the densely packed initial condition. For $r \geq 1$ the initial condition is random, and on every level each particle is at distance at most $r$ to the right of its densely packed position. The name is by analogy with the nonintersecting paths: Theorem 3.2 shows that when $\eta_\ell$ approaches $-1$ at the right rate, these initial conditions have the same effect on the limiting kernel as the inlier endpoints.

For a time $T \geq 0$, let $\psi = \psi_0 \cdot \psi_T$, that is,

$$\psi(x) = e^{T(x-1)} \prod_{\ell=1}^{r} \frac{x - \eta_\ell}{1 - \eta_\ell}.$$

Let $h_k = \lfloor \dfrac{k+1}{2} \rfloor$ denote the number of particles on level $k$, and let $a_k = a$ for odd $k$ and $a_k = a + 1$ for even $k$. Let $\widetilde{J}_z^{(k)} = J_z^{(a_k,b)} / \left\| J_z^{(a_k,b)} \right\|$ denote the orthonormal Jacobi polynomials for the weight $w_k(x) = (1-x)^{a_k}(1+x)^b$, where the norm is in $L^2\big([-1,1], w_k(x)\,dx\big)$.

Fix a level $k$ and write $m = h_k$. For sites $z_1 < \cdots < z_m$ in $\mathbb{Z}_{\geq 0}$, let

$$H_k(z_1, \ldots, z_m) = \lim_{x_1, \ldots, x_m \to 1} \frac{\det\left[\widetilde{J}^{(k)}_{z_{m+1-i}}(x_j)\right]_{i,j=1}^{m}}{\det\left[x_j^{m-i}\right]_{i,j=1}^{m}},$$

which is positive [9, Section 4]. For a function $\varphi$ on $[-1,1]$, define the matrix $T_k^{\varphi}$, indexed by configurations of $m$ particles on level $k$, by

$$T_k^{\varphi}(z, z') = \frac{H_k(z')}{H_k(z)} \det\left[\int_{-1}^{1} \varphi(x)\, \widetilde{J}^{(k)}_{z_i}(x)\, \widetilde{J}^{(k)}_{z'_j}(x)\, w_k(x)\, dx\right]_{i,j=1}^{m}.$$

This is the matrix $T_n^{\varphi}$ of [9, Section 5], written with orthonormal polynomials. Its row sums are $\varphi(1)^m$, and $T_k^{\varphi_1} T_k^{\varphi_2} = T_k^{\varphi_1 \varphi_2}$ [9, Proposition 5.1]. For $\varphi(x) = e^{t(x-1)}$ it is the transition matrix of level $k$ of the Jacobi growth process at time $t$, when that level is observed alone.

**Proposition 2.1.** Start the Jacobi growth process from the initial condition with inliers at $\eta_1, \ldots, \eta_r$. Then at time $T$, the particle locations form a determinantal point process on $\mathbb{Z}_{\geq 0} \times \mathbb{Z}_+$ with correlation kernel

$$\begin{aligned}
K_\psi\big((z,k),(z',k')\big) = \frac{1}{2\pi \mathbf{i}} \int_{-1}^{1} dx \oint du\, \frac{\psi(x)}{\psi(u)}\, \widetilde{J}_z^{(k)}(x) \widetilde{J}_{z'}^{(k')}(u) \frac{(1-x)^{h_k + a_k}(1+x)^b}{(1-u)^{h_{k'}}(x-u)} \\
+ \mathbf{1}_{k \geq k'} \int_{-1}^{1} \widetilde{J}_z^{(k)}(x) \widetilde{J}_{z'}^{(k')}(x) (1-x)^{h_k - h_{k'} + a_k}(1+x)^b\, dx,
\end{aligned}$$

where the $u$–contour is a counterclockwise loop which encloses $[-1,1]$ and none of the points $\eta_1, \ldots, \eta_r$.

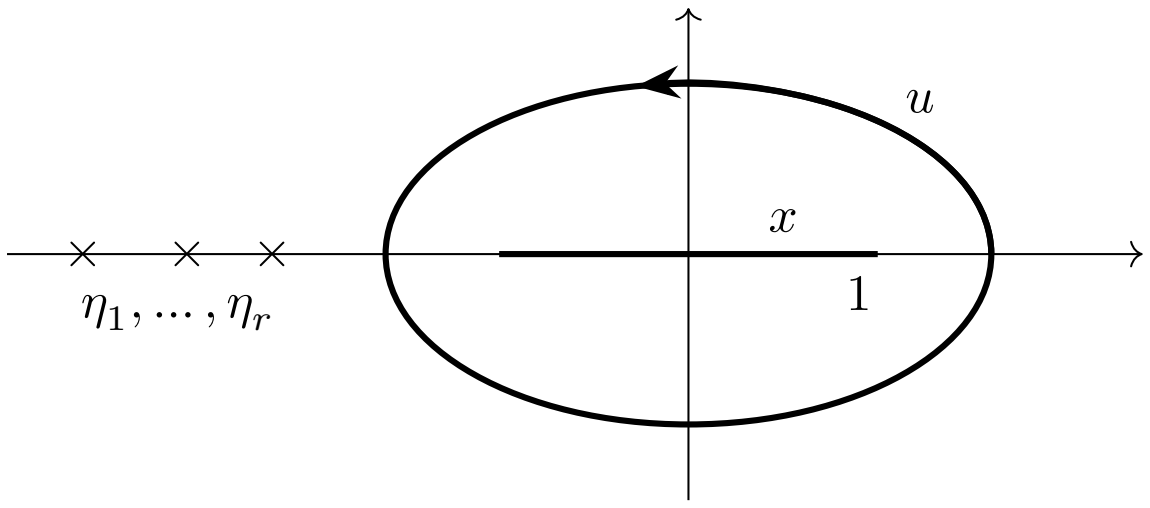

Figure 4: The contours in Proposition 2.1.

This is proved exactly as [9, Theorem 2.1]; we only indicate where the function $\psi$ enters. For $\psi = \psi_T$ the statement is [9, Theorem 2.1], written with orthonormal polynomials; the two forms of the kernel differ by a conjugation, which does not change the correlation functions. The proof in [9, Section 6] applies to $\psi = \psi_0\psi_T$ once the contour is chosen as in the statement.

By [9, Section 5], the configuration at time $T$ has distribution $P^{\psi}$, and by [9, Lemma 4.1 and equations (19), (29)], which hold for every $\psi \in C^1[-1,1]$, its restriction to the first $n$ levels is the product of determinants [9, equation (32)] with $\psi$ in place of $\psi_\gamma$. The kernel is then computed in [9, Proposition 6.1] and in the lemma that follows it, where the function is called $E$. These proofs use four properties of $E$:

(a) $E(1) = 1$, in [9, equation (22)];

(b) the expansion of $(x-1)^j E(x)$ in Jacobi polynomials converges at the points of the contour; this holds because $\psi$ is entire;

(c) $1/E$ is analytic on and inside the contour, so that the functions $\Phi$ of [9, Proposition 6.1], which are contour integrals of $\widetilde{J}_z^{(k)}(w)\, E(w)^{-1}(w-1)^{-j-1}$, are given by the residue at $w = 1$;

(d) $E$ is analytic at $1$, in the last step of the proof of [9, Theorem 2.1].

The function $\psi = \psi_0\psi_T$ is entire, $\psi(1) = 1$, and its zeros are $\eta_1, \ldots, \eta_r$. Hence all four properties hold when the contour encloses $[-1,1]$ and none of the points $\eta_\ell$, and the result is [9, equation (13)] with $e^{\gamma(x-u)}$ replaced by $\psi(x)/\psi(u)$.

## 2.4 Extended Airy Kernel with Parameters

The kernel $L^{\alpha,r,\gamma'}$ will be compared with a kernel from the soft edge, which we now recall. Baik, Ben Arous and Péché [5] studied the largest eigenvalue of a complex sample covariance matrix whose covariance has $r$ eigenvalues different from the others. When these $r$ eigenvalues are below a critical value, the largest eigenvalue has Tracy–Widom fluctuations, governed by the Airy kernel [25]; when they are above it, the $r$ largest eigenvalues separate from the rest. At the critical value there is a transition, governed by the Airy kernel multiplied by a rational factor inside its double contour integral, with a real parameter measuring the distance to criticality. Borodin and Péché [8] extended this kernel to several times, with two sets of real parameters, as a limit in a directed percolation model. Closely related kernels appear for nonintersecting Brownian motions with outliers [2, 4]. We will only need their kernel with one set of parameters, all equal, which is the following.

For $\mathfrak{b} \in \mathbb{R}$ and $\vartheta_1, \vartheta_2, \xi_1, \xi_2 \in \mathbb{R}$ define

$$
\begin{aligned}
\mathcal{A}^{r,\mathfrak{b}}(\vartheta_1, \xi_1; \vartheta_2, \xi_2) = {} & -\mathbf{1}_{\vartheta_2 > \vartheta_1}\, \mathcal{G}_{\vartheta_2 - \vartheta_1}(\xi_1, \xi_2) \\
& + \frac{1}{(2\pi \mathbf{i})^2} \int_{\Sigma_\zeta} d\zeta \int_{\Sigma_\omega} d\omega\, \frac{e^{(\zeta - \vartheta_1)^3/3 - \xi_1(\zeta - \vartheta_1)}}{e^{(\omega - \vartheta_2)^3/3 - \xi_2(\omega - \vartheta_2)}} \left( \frac{\omega - \mathfrak{b}}{\zeta - \mathfrak{b}} \right)^r \frac{1}{\zeta - \omega},
\end{aligned} \tag{4}
$$

where, for $\vartheta > 0$,

$$
\mathcal{G}_\vartheta(\xi_1, \xi_2) = \frac{1}{\sqrt{4\pi\vartheta}} \exp\left( -\frac{(\xi_1 - \xi_2)^2}{4\vartheta} - \frac{\vartheta(\xi_1 + \xi_2)}{2} + \frac{\vartheta^3}{12} \right),
$$

and, for real numbers $y_0 < x_0 < \mathfrak{b}$,

$$
\Sigma_\zeta = \{x_0 + \varrho e^{\pm \mathbf{i}\pi/3} : \varrho \geq 0\}, \qquad \Sigma_\omega = \{y_0 + \varrho e^{\pm 4\pi \mathbf{i}/5} : \varrho \geq 0\},
$$

both oriented from the lower half–plane to the upper half–plane; see Figure 5. So $\Sigma_\zeta$ passes to the left of $\mathfrak{b}$, and $\Sigma_\omega$ lies to the left of $\Sigma_\zeta$. The integral converges absolutely because $\Re\zeta^3 \to -\infty$ on $\Sigma_\zeta$ and $\Re\omega^3 \to +\infty$ on $\Sigma_\omega$, and it does not depend on $x_0, y_0$. (The rays of $\Sigma_\omega$ may be rotated to any direction $e^{\pm \mathbf{i}\theta}$ with $\pi/2 < \theta < 5\pi/6$; the direction $4\pi/5$ is the one used in the proof.)

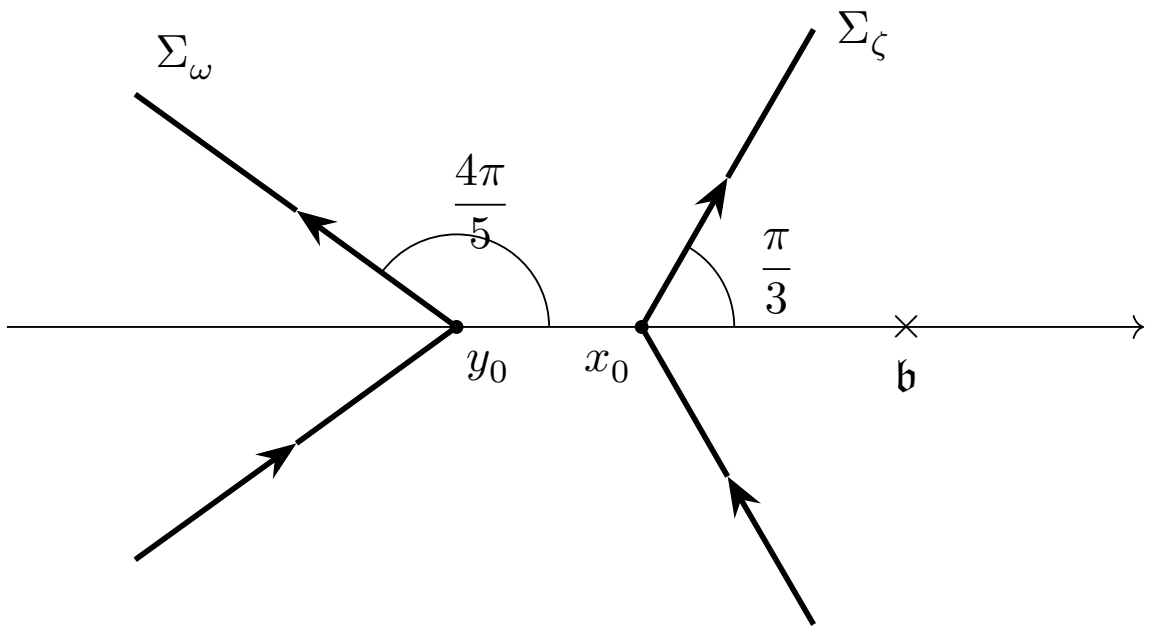

Figure 5: The contours $\Sigma_\zeta$ and $\Sigma_\omega$ in (4).

When $r = 0$ the parameter $\mathfrak{b}$ plays no role, and $\mathcal{A}^{0,\mathfrak{b}}$ is the extended Airy kernel [23, 16]:

$$
\mathcal{A}^{0,\mathfrak{b}}(\vartheta_1, \xi_1; \vartheta_2, \xi_2) =
\begin{cases}
\displaystyle\int_0^\infty e^{-\lambda(\vartheta_1 - \vartheta_2)}\, \mathsf{Ai}(\xi_1 + \lambda)\, \mathsf{Ai}(\xi_2 + \lambda)\, d\lambda, & \vartheta_1 \geq \vartheta_2, \\
-\displaystyle\int_{-\infty}^0 e^{-\lambda(\vartheta_1 - \vartheta_2)}\, \mathsf{Ai}(\xi_1 + \lambda)\, \mathsf{Ai}(\xi_2 + \lambda)\, d\lambda, & \vartheta_1 < \vartheta_2.
\end{cases}
$$

For general $r$, the kernel $\mathcal{A}^{r,\mathfrak{b}}(\vartheta_1, \xi_1; \vartheta_2, \xi_2)$ is the kernel $K_{\mathsf{Ai};X,Y}(\vartheta_1, \xi_1; \vartheta_2, \xi_2)$ of [8, Definition 1] with $X = \{\mathfrak{b}, \ldots, \mathfrak{b}\}$ ($r$ times) and $Y = \emptyset$, after accounting for the orientation of their contours. At equal times $\vartheta_1 = \vartheta_2$ it is the kernel of [5] with all $r$ parameters equal to $\mathfrak{b}$; at different times the parameter appears as $\mathfrak{b} - \vartheta_i$ at time $\vartheta_i$.

# 3 Results and Proofs

## 3.1 Main Results

We will first define the new kernel.

**Definition 3.1.** For $\alpha > -1$, let

$$\tilde{I}_\alpha(v) = \sum_{k=0}^{\infty} \frac{v^k}{k!\,\Gamma(k+\alpha+1)},$$

so that $I_\alpha(2\sqrt{v}) = v^{\alpha/2}\,\tilde{I}_\alpha(v)$. For an integer $r \geq 0$, $\gamma' > 0$, $\tau_1, \tau_2 \in \mathbb{R}$ and $X, Y > 0$, define

$$\begin{aligned} L^{\alpha,r,\gamma'}(\tau_1, X; \tau_2, Y) = {} & -p^{\alpha}_{(\tau_2-\tau_1)/2}(X,Y)\,\mathbf{1}_{\tau_2>\tau_1} \\ & + \frac{1}{2\pi i}\int_{\delta+i\mathbb{R}} dz \int_{-\infty}^{0} dw\, Y^\alpha |w|^\alpha\, \tilde{I}_\alpha(Yw)\,\tilde{I}_\alpha(Xz)\, \frac{e^{z^2/2-\tau_1 z}}{e^{w^2/2-\tau_2 w}} \left(\frac{w-\gamma'}{z-\gamma'}\right)^r \frac{1}{z-w}, \end{aligned} \tag{5}$$

where $0 \leq \delta < \gamma'$ and the $z$–contour is oriented upward. The integral converges absolutely and does not depend on $\delta$. When $r = 0$ this is the hard–edge Pearcey kernel. At equal times $\tau_1 = \tau_2 = \tau$, the kernel $L^{\alpha,r,\gamma'}(\tau, X; \tau, Y)$ already appears in a special case of [13, Theorem 1.3], as the limit of a non–central Wishart ensemble in which all but finitely many squared singular values of the source sit at the critical value and the remaining ones are smaller by a factor of order $\sqrt{N}$; there these exceptional values are called outliers. The two kernels agree after the change of variables $u = -w$, $v = -z$, $\sigma_j = \gamma'$, up to transposition of the arguments and a conjugation, neither of which changes the correlation functions.

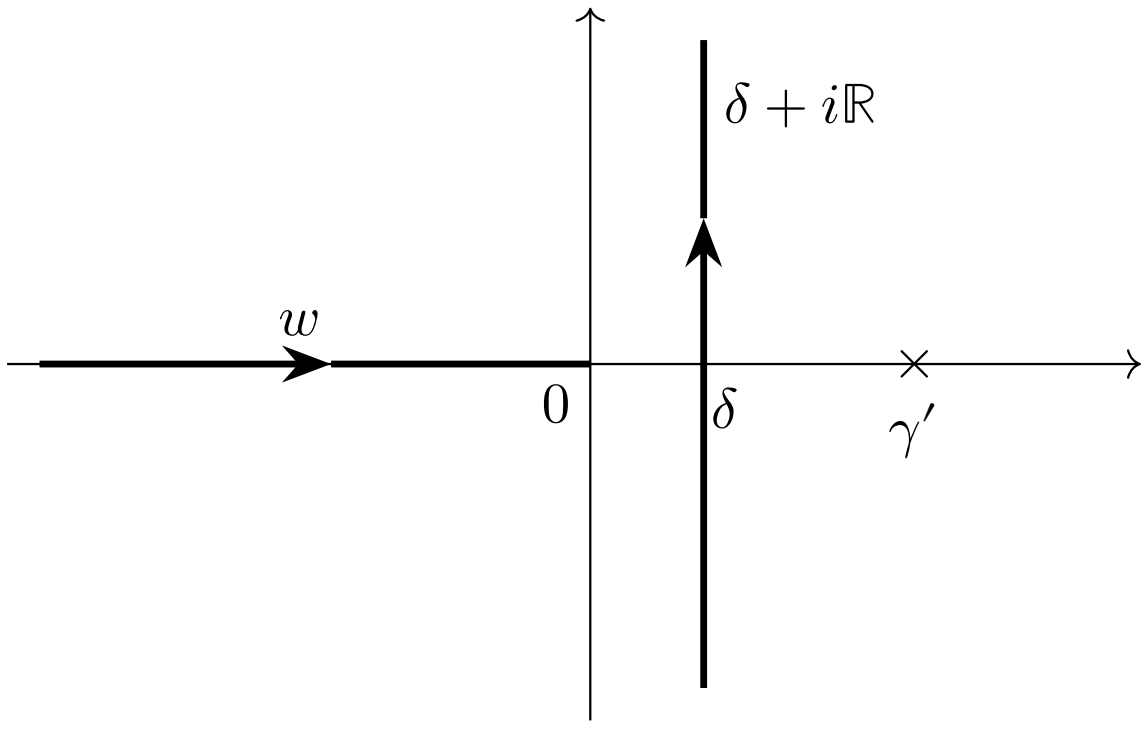

Figure 6: Contour integrals.

The main results are that this kernel arises in the limit for both the nonintersecting squared Bessel paths with inliers, and for the Jacobi growth process for certain initial conditions.

**Theorem 3.1.** Fix $\alpha > -1$, $q > 0$, an integer $r \geq 0$ and $\gamma > 0$. For $n \geq r$, consider $n$ nonintersecting squared Bessel paths starting at $0$, where the endpoints are

$$b_1 = \cdots = b_{n-r} = 2qn, \qquad b_{n-r+1} = \cdots = b_n = \gamma\sqrt{n}.$$

Let

$$c_n = \frac{2q}{(1+q)^2\sqrt{n}}.$$

Then for all $\tau_1, \tau_2 \in \mathbb{R}$ and $X, Y > 0$,

$$\lim_{n\to\infty} c_n\, K_n^{\mathsf{P}}\left(\frac{1}{1+q} + \frac{q\tau_1}{(1+q)^2\sqrt{n}}, c_n X; \frac{1}{1+q} + \frac{q\tau_2}{(1+q)^2\sqrt{n}}, c_n Y\right) = L^{\alpha,r,\gamma/(2q)}(\tau_1, X; \tau_2, Y).$$

For a single time and integer $\alpha$, Theorem 3.1 is equivalent to a special case of [13, Theorem 1.3], through the correspondence between the paths at a fixed time and non–central Wishart matrices in Section 2.2; the authors of [13] also note that their results extend to non–integer $\nu_0 > -1$. The new content of Theorem 3.1 is the two–time kernel.

This theorem will be proved in section 3.2.

**Theorem 3.2.** Fix $a, b > -1$, an integer $r \geq 0$ and $g > 0$. For each $N$, start the Jacobi growth process from the initial condition with inliers at

$$\eta_1 = \cdots = \eta_r = -1 - \frac{g}{\sqrt{N}},$$

and run it until time $T = N/2$. Let $\rho_m^{\Delta}$ denote the $m$–th correlation function of the holes, that is, $\rho_m^{\Delta}\big((z_1, k_1), \ldots, (z_m, k_m)\big)$ is the probability that none of the distinct sites $(z_1, k_1), \ldots, (z_m, k_m)$ is occupied by a particle. Let the sites and levels depend on $N$ in such a way that each $k_i$ has constant parity and

$$\lim_{N \to \infty} \frac{h_{k_i} - N}{\sqrt{N}} = \sigma_i, \qquad \lim_{N \to \infty} \frac{z_i}{N^{1/4}} = \nu_i > 0.$$

Assume that for every pair $i \neq j$, either $\sigma_i \neq \sigma_j$, or $k_i = k_j$ for all $N$. Then

$$\lim_{N \to \infty} N^{m/4} \, \rho_m^{\Delta}\big((z_1, k_1), \ldots, (z_m, k_m)\big) = \det \Big[ 2\sqrt{\nu_i \nu_j} \cdot L^{b,r,g/2}\big(\sigma_i, \nu_i^2; \sigma_j, \nu_j^2\big) \Big]_{i,j=1}^{m}.$$

In particular, the limit does not depend on $a$.

For $r = 0$ this is Theorem 2.3 of Cerenzia–Kuan [9].

This theorem will be proved in section 3.3.

There is also a natural description of the inliers:

**Proposition 3.1.** Let $0 < \theta \leq \dfrac{1}{2}$.

(a) For every level $k$, the matrix $T_k^{(\theta)} = T_k^{\varphi_\theta}$ with $\varphi_\theta(x) = 1 + \theta(x - 1)$ is a stochastic matrix, and $T_k^{(\theta)}(z, z') > 0$ only if $|z_i' - z_i| \leq 1$ for every $i$, where $z_1 < \cdots < z_m$ and $z_1' < \cdots < z_m'$. (See also [9, Proposition 5.1(4)] for a related sufficient condition.)

(b) Let $\eta_1, \ldots, \eta_r < -1$ and $\theta_\ell = \dfrac{1}{1 - \eta_\ell}$. The initial condition with inliers at $\eta_1, \ldots, \eta_r$ is obtained from the densely packed configuration by applying, in any order, the $r$ steps of the Markov chain on interlacing configurations of [9, Section 5] with parameters $\theta_1, \ldots, \theta_r$. In particular $P^{\psi_0}$ is a probability measure, and every particle is at most $r$ sites to the right of its densely packed position.

For a level $k$ and $z \in \mathbb{Z}_{\geq 0}$ let $A_k(z)$ be the coefficient of $J_z^{(a_k, b)}$ in $x J_z^{(a_k, b)}(x)$, that is,

$$A_k(z) = \frac{b^2 - a_k^2}{(2z + a_k + b)(2z + a_k + b + 2)} \quad (z \geq 1), \qquad A_k(0) = \frac{b - a_k}{a_k + b + 2},$$

and put $s_k(z) = 1 - \theta + \theta A_k(z)$. For a run of $\ell$ consecutive sites $z, z + 1, \ldots, z + \ell - 1$, let $D_k(z, \ell)$ be the determinant of the $\ell \times \ell$ tridiagonal matrix with diagonal entries $s_k(z + i)$, entries $\theta R_k(z + i)$ in position $(i, i + 1)$ and entries $\theta L_k(z + i + 1)$ in position $(i + 1, i)$, for $0 \leq i \leq \ell - 2$; for instance $D_k(z, 2) = s_k(z) s_k(z + 1) - \theta^2 R_k(z) L_k(z + 1)$.

**Proposition 3.2.** Let $0 < \theta \leq \dfrac{1}{2}$. One step of the Markov chain on interlacing configurations of [9, Section 5] with the function $1 + \theta(x - 1)$ is the following random update. It takes place in a single unit of time. Within a level, all the particles move simultaneously: the new configuration of the level is chosen as a whole. The levels are treated one after another, in the order $k = 1, 2, 3, \ldots$, because the choice on level $k$ depends on the new configuration of level $k - 1$ (and on the old configuration of level $k$, but on nothing else).

(a) Let $z_1 < \cdots < z_m$ be the sites of the particles on level $k$ before the step. To a configuration $z'_1 < \cdots < z'_m$ with $|z'_i - z_i| \leq 1$ for all $i$, assign the weight

$$W_k(z, z') = \prod_{i\,:\,z'_i \neq z_i} \theta\, V_k(z_i, z'_i) \;\cdot\; \prod_{\text{runs}} D_k(z, \ell),$$

where $V_k(z, z+1) = R_k(z)$, $V_k(z, z-1) = L_k(z)$, and the second product is over the maximal runs $z_i, z_i + 1, \ldots, z_i + \ell - 1$ of particles on consecutive sites that all stay ($z' = z$ on the run). All other configurations get weight $0$.

(b) The new configuration of level $k$ is chosen among the configurations $z'$ interlacing with the new configuration of level $k-1$, with probability proportional to $W_k(z, z')$. (On level $1$ there is no condition and the weights sum to $1$.)

All the weights are nonnegative.

In words: each particle steps to the right or to the left with weights $\theta R_k(z)$ and $\theta L_k(z)$ and stays with weight $s_k(z)$; neighbouring particles that both stay are weighted by a determinant, which removes the possibility that they exchange places; steps that would break the interlacing with the already updated level below are excluded, and the remaining possibilities are renormalized. In particular a particle that must move in order to keep the interlacing moves with probability one, and on level $1$ the particle moves to $z+1$ with probability $\theta R_1(z)$ and to $z-1$ with probability $\theta L_1(z)$.

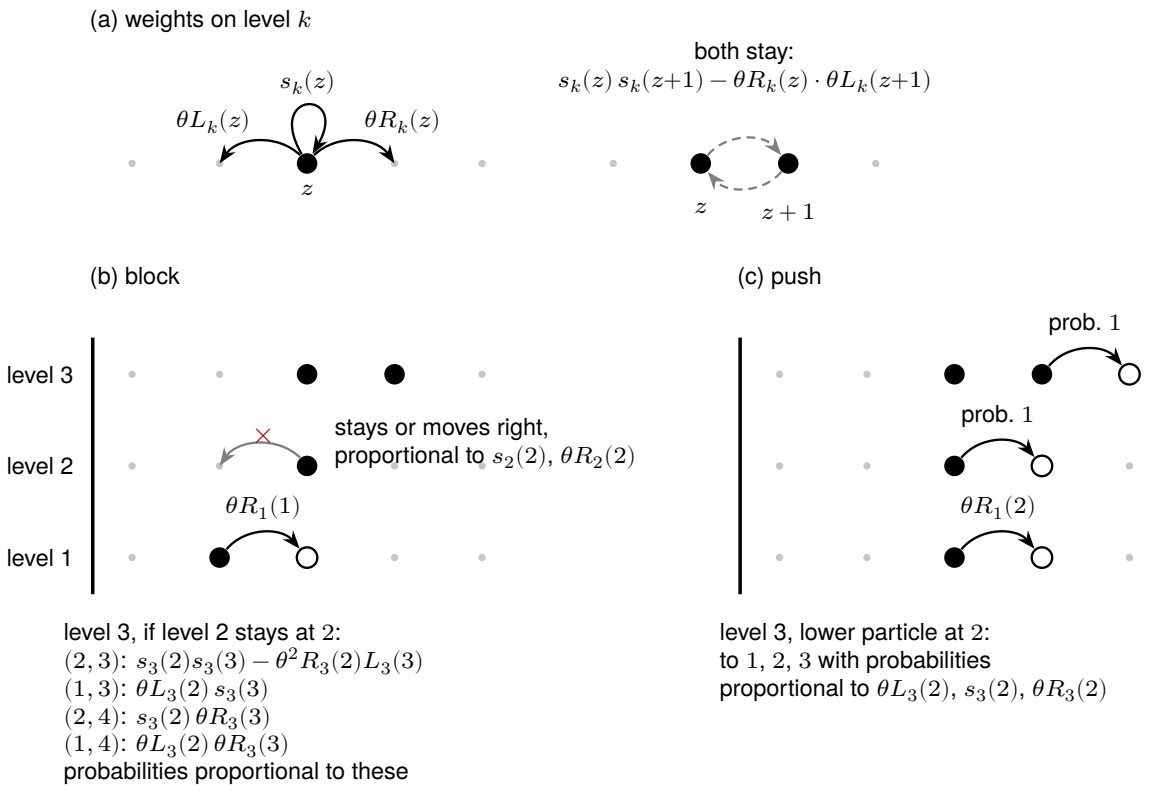

Figure 7: One step of the Bernoulli dynamics.

Next, we state the BBP convergence:

**Theorem 3.3.** Let $\alpha > -1$, let $r \geq 0$ be an integer, and let $\mathfrak{b}, \vartheta_1, \vartheta_2, \xi_1, \xi_2 \in \mathbb{R}$. For $\tau > 0$ set

$$\mu = \left(\frac{4\tau}{9}\right)^{1/3}, \qquad \Theta = \left(\frac{2}{3}\right)^{4/3} \tau^{5/3},$$

and, for $i = 1, 2$,

$$\gamma' = \frac{\tau}{3} + \mu\, \mathfrak{b}, \qquad \tau_i = \tau + 3\mu\, \vartheta_i, \qquad X_i = \frac{4}{27}\tau_i^3 - \Theta\, \xi_i,$$

$$\mathfrak{h}_i = \left(\frac{X_i \tau_i}{3}\right)^{-\alpha/2} \exp\left(-\frac{5\tau_i^2}{18} + 2\sqrt{\frac{X_i \tau_i}{3}}\right).$$

Then $\gamma' > 0$ and $X_1, X_2 > 0$ for all sufficiently large $\tau$, and

$$\lim_{\tau\to+\infty} \Theta \frac{\mathfrak{h}_2}{\mathfrak{h}_1} L^{\alpha,r,\gamma'}(\tau_1, X_1; \tau_2, X_2) = \mathcal{A}^{r,\mathfrak{b}}(\vartheta_1, \xi_1; \vartheta_2, \xi_2),$$

where $L^{\alpha,r,\gamma'}$ is the kernel (5) and $\mathcal{A}^{r,\mathfrak{b}}$ is the kernel (4). The factor $\mathfrak{h}_2/\mathfrak{h}_1$ is a conjugation, which does not change the correlation functions, and $\Theta$ is the Jacobian of the change of variables from $X$ to $\xi$. The limit does not depend on $\alpha$.

Theorem 3.3 generalizes an open problem of Forrester and Liu. In [13], the transition from their critical kernel to the Airy kernel is listed among the problems for future research; when there are no additional matrix factors, their critical kernel is the hard–edge Pearcey kernel at a single time. Theorem 3.3 proves this transition in that case and extends it in two directions: to several times, where the limit is the extended Airy kernel, and to $r$ inliers, where the limit is the extended Airy kernel with parameters of Borodin and Péché [8], which at equal times is the kernel of Baik, Ben Arous and Péché [5]. That the hard–edge Pearcey kernel interpolates between the Airy and Bessel [12, 26] kernels was already indicated in [21], and the opposite transition, to the Bessel kernel as $\tau \to -\infty$, is proved in [13]. For the Pearcey process [27] without a hard edge, the transition to the Airy process was proved in [1], and it was expected in [3] that the process with inliers tends to the Airy process with outliers; Theorem 3.3 is the hard–edge counterpart of that statement.

## 3.2 Proof of Theorem 3.1

Since this proof is a standard asymptotic analysis, we can keep it “short and sweet.”

The large factors combine into a single phase. With $b_j = 2qn$, the $w$–dependent factors in (3) satisfy $e^{w/(2q)}\left(1 - \dfrac{w}{2qn}\right)^n = e^{nf_0(w/(2qn))}$, where $f_0(\zeta) = \zeta + \log(1 - \zeta)$, and similarly for $z$ with $e^{-nf_0(z/(2qn))}$. The function $f_0$ has a double zero at $\zeta = 0$, with $f_0(\zeta) = -\dfrac{\zeta^2}{2} + O(\zeta^3)$, and a logarithmic singularity at the endpoint $\zeta = 1$. The inlier endpoints $c = \gamma\sqrt{n}$ sit at $\zeta = \dfrac{\gamma}{2q\sqrt{n}}$, which tends to the saddle point. The saddle point is plotted in Figure 8.

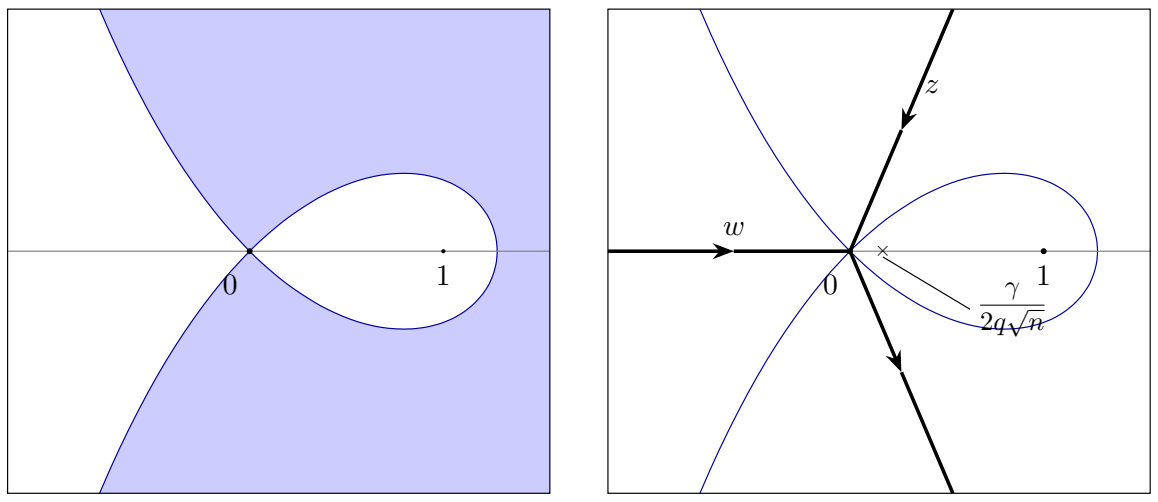

Figure 8: The illustration of the saddle point and the contours.

We next treat the transition density term. For $c > 0$ we have $c \cdot p^{\alpha}_{ct}(cx, cy) = p^{\alpha}_t(x, y)$. Write $s_n, t_n$ for the two times in Theorem 3.1. Since $t_n - s_n = c_n \cdot \dfrac{\tau_2 - \tau_1}{2}$,

$$c_n \, p^{\alpha}_{t_n - s_n}(c_n X, c_n Y) \, \mathbf{1}_{t_n > s_n} = p^{\alpha}_{(\tau_2 - \tau_1)/2}(X, Y) \, \mathbf{1}_{\tau_2 > \tau_1}$$

for every $n$, so it remains to treat the double integral. Put $\kappa = \dfrac{q}{1+q}$ and

$$d_1 = 1 - \frac{\tau_1}{(1+q)\sqrt{n}}, \qquad d_2 = 1 - \frac{\tau_2}{(1+q)\sqrt{n}}, \qquad \text{so that} \qquad 1 - s_n = \kappa d_1, \quad 1 - t_n = \kappa d_2.$$

By the definition of $p^\alpha$ at negative time,

$$p_{t-1}(w,y)w^\alpha = -\frac{e^{(w+y)/(2(1-t))}y^\alpha|w|^\alpha}{(2(1-t))^{1+\alpha}}\tilde{I}_\alpha\left(\frac{wy}{4(1-t)^2}\right), \qquad p_{1-s}(x,z)z^{-\alpha} = \frac{e^{-(x+z)/(2(1-s))}}{(2(1-s))^{1+\alpha}}\tilde{I}_\alpha\left(\frac{xz}{4(1-s)^2}\right).$$

The figure shows where the double integral concentrates. The function $f_0$ is real and increasing on $(-\infty, 0)$ with $f_0(0) = 0$, so $f_0(\zeta) < 0$ for $\zeta < 0$, which is the $w$–contour. We deform the $z$–contour to the two rays in the figure, which still enclose the endpoint $\zeta = 1$ and the inlier point $\zeta = \dfrac{\gamma}{2q\sqrt{n}}$, and on which $\Re f_0 > 0$ except near $\zeta = 0$. Hence $e^{nf_0(w/(2qn))-nf_0(z/(2qn))}$ is exponentially small unless both variables are close to the saddle point. Near that point, $f_0(\zeta) = -\dfrac{\zeta^2}{2} + O(\zeta^3)$, so $nf_0(\zeta)$ is of order $1$ exactly when $\zeta$ is of order $n^{-1/2}$. The phase is evaluated at $\zeta = w/(2qn)$ and at $\zeta = z/(2qn)$, so this happens when $w$ and $z$ are of order $2qn \cdot n^{-1/2} = 2q\sqrt{n}$. We therefore write

$$w = 2q\sqrt{n}\,\widetilde{w}, \qquad z = 2q\sqrt{n}\,\tilde{z},$$

with $\widetilde{w}$ and $\tilde{z}$ of order $1$. Then $w/(2qn) = \widetilde{w}/\sqrt{n}$, and $nf_0(\widetilde{w}/\sqrt{n}) - nf_0(\tilde{z}/\sqrt{n}) \to -\dfrac{\widetilde{w}^2}{2} + \dfrac{\tilde{z}^2}{2}$. From now on we drop the tildes and write $w$ and $z$ for the new variables. Write $\gamma' = \gamma/(2q)$; in the new variables the inlier point is $z = \gamma'$. The double integral of $c_n K_n^{\mathsf{P}}$ becomes

$$-\frac{1}{2\pi\mathbf{i}}\int_{-\infty}^{0} dw \int dz\, \frac{G_n(w,z)}{w-z},$$

where $G_n$ is the product of the following factors:

1. the inlier factor $\left(\dfrac{w-\gamma'}{z-\gamma'}\right)^r$;
2. the bulk factor, combined with part of the exponential, $e^{\sqrt{n}(w-z)}\left(\dfrac{1-w/\sqrt{n}}{1-z/\sqrt{n}}\right)^{n-r} = e^{nf_0(w/\sqrt{n})-nf_0(z/\sqrt{n})}\left(\dfrac{1-z/\sqrt{n}}{1-w/\sqrt{n}}\right)^r$;
3. the time factor $e^{\tau_2 w/d_2-\tau_1 z/d_1}$;
4. the factor $e^{(Y/d_2-X/d_1)/((1+q)\sqrt{n})}$;
5. the Bessel factors $-Y^\alpha|w|^\alpha\,\tilde{I}_\alpha\left(\dfrac{Yw}{d_2^2}\right)\tilde{I}_\alpha\left(\dfrac{Xz}{d_1^2}\right)$;
6. the constant $d_1^{-1-\alpha}d_2^{-1-\alpha}$.

Here items 2, 3 and 4 together are the exponential factor $e^{(w+y)/(2(1-t))-(x+z)/(2(1-s))+(z-w)/2}$ in the new variables: since $\dfrac{1}{2\kappa} = \dfrac{1+q}{2q}$ and $(1+q)\sqrt{n}\,(1-d_2) = \tau_2$, its $w$–part is $\sqrt{n}\,w + \dfrac{\tau_2 w}{d_2} + \dfrac{Y}{(1+q)\sqrt{n}\,d_2}$, and similarly for $z$. Item 6 collects the constants: the Jacobian and $\dfrac{1}{w-z}$ give $c_n \cdot 2q\sqrt{n} = (2\kappa)^2$, the prefactors give $(2\kappa d_1)^{-1-\alpha}(2\kappa d_2)^{-1-\alpha}$, and $y^\alpha|w|^\alpha$ gives $(2\kappa)^{2\alpha}Y^\alpha|w|^\alpha$; all powers of $2\kappa$ cancel. Items 1 and 6 are exact for every $n$.

**Lemma 3.1.** For fixed $w < 0$ and $z \in \mathbb{C} \setminus \{\gamma'\}$, as $n \to \infty$:

1. $e^{nf_0(w/\sqrt{n})-nf_0(z/\sqrt{n})} \to e^{-w^2/2+z^2/2}$ and $\left(\dfrac{1-z/\sqrt{n}}{1-w/\sqrt{n}}\right)^r \to 1$;

2. $d_1, d_2 \to 1$, so $e^{\tau_2 w/d_2 - \tau_1 z/d_1} \to e^{\tau_2 w - \tau_1 z}$, and the factor in item 4 tends to $1$;

3. $\tilde{I}_\alpha\left(\dfrac{Yw}{d_2^2}\right) \to \tilde{I}_\alpha(Yw)$ and $\tilde{I}_\alpha\left(\dfrac{Xz}{d_1^2}\right) \to \tilde{I}_\alpha(Xz)$, and $d_1^{-1-\alpha} d_2^{-1-\alpha} \to 1$.

Hence

$$G_n(w,z) \to G_\infty(w,z) = -Y^\alpha |w|^\alpha \, \tilde{I}_\alpha(Yw) \, \tilde{I}_\alpha(Xz) \, \frac{e^{z^2/2 - \tau_1 z}}{e^{w^2/2 - \tau_2 w}} \left(\frac{w - \gamma'}{z - \gamma'}\right)^r.$$

***Proof*** For item 1, $n f_0(\zeta/\sqrt{n}) = -\dfrac{\zeta^2}{2} + O(n^{-1/2})$ for fixed $\zeta$, since $f_0(\zeta) = -\dfrac{\zeta^2}{2} - \dfrac{\zeta^3}{3} - \cdots$. Item 2 holds because $1 - d_i = O(n^{-1/2})$. Item 3 holds because $\tilde{I}_\alpha$ is entire. ■

On the rays of Figure 8, the upper ray is traversed inward and the lower ray outward, so the $z$–contour runs downward through $0$. By Cauchy's theorem the limiting rays can be replaced by $-\mathbf{i}\mathbb{R}$, and then by $\delta + \mathbf{i}\mathbb{R}$ traversed upward, for $0 \le \delta < \gamma'$. Reversing the orientation and writing $\dfrac{1}{w - z} = -\dfrac{1}{z - w}$ turns

$$-\frac{1}{2\pi \mathbf{i}} \int_{-\infty}^{0} dw \int \frac{G_\infty(w,z)}{w - z} \, dz$$

into the double integral in (5) with $\gamma' = \gamma/(2q)$. Together with the transition density term, this gives Theorem 3.1.

## 3.3 Proof of Propositions 3.1, 3.2 and Theorem 3.2

### Proof of Proposition 3.1

Fix a level $k$, write $m = h_k$, and let $M$ be the matrix indexed by $\mathbb{Z}_{\ge 0}$ with entries

$$M(y,y') = \int_{-1}^{1} \varphi_\theta(x) \, \widetilde{J}_y^{(k)}(x) \, \widetilde{J}_{y'}^{(k)}(x) \, w_k(x) \, dx,$$

so that $T_k^{(\theta)}(z,z') = \dfrac{H_k(z')}{H_k(z)} \det\left[M(z_i, z_j')\right]_{i,j=1}^{m}$. In words, the entries of $T$ are minors of $M$, so we need $M$ to be totally nonnegative. We will use the fact that a tridiagonal matrix with nonnegative entries whose principal minors are nonnegative is totally nonnegative [14].

$M$ is tridiagonal with nonnegative entries. By the three–term recurrence, $x\widetilde{J}_y^{(k)}$ is a combination of $\widetilde{J}_{y-1}^{(k)}, \widetilde{J}_y^{(k)}, \widetilde{J}_{y+1}^{(k)}$, so $M(y,y') = 0$ for $|y - y'| \ge 2$. The diagonal entries are $M(y,y) = 1 - \theta + \theta A_k(y)$, where $A_k(y) = \displaystyle\int x \, \widetilde{J}_y^{(k)}(x)^2 w_k(x) \, dx \in (-1,1)$, so $M(y,y) > 1 - 2\theta \ge 0$. The off–diagonal entries are $\theta \displaystyle\int x \, \widetilde{J}_y^{(k)} \widetilde{J}_{y+1}^{(k)} w_k \, dx > 0$, since the leading coefficients of the $\widetilde{J}_y^{(k)}$ are positive.

$M$ is totally nonnegative. For finitely supported $(c_y)$,

$$\sum_{y,y'} c_y \, M(y,y') \, c_{y'} = \int_{-1}^{1} \varphi_\theta(x) \left| \sum_y c_y \widetilde{J}_y^{(k)}(x) \right|^2 w_k(x) \, dx \ge 0,$$

because $\varphi_\theta(x) \ge 1 - 2\theta \ge 0$ on $[-1,1]$. Hence every principal minor of $M$ is nonnegative. Therefore, by the aforementioned result from [14], we have $\det[M(z_i, z_j')] \ge 0$ whenever $z_1 < \cdots < z_m$ and $z_1' < \cdots < z_m'$. Since $H_k > 0$, every entry of $T_k^{(\theta)}$ is nonnegative. Its row sums are $\varphi_\theta(1)^m = 1$, so $T_k^{(\theta)}$ is stochastic.

<u>Each particle moves by at most one site.</u> Suppose $z'_p \geq z_p + 2$ for some $p$. For $i \leq p \leq j$ we have $z'_j \geq z'_p \geq z_p + 2 \geq z_i + 2$, so $M(z_i, z'_j) = 0$. The matrix $[M(z_i, z'_j)]$ then has a zero block in rows $1, \ldots, p$ and columns $p, \ldots, m$. Since $p + (m - p + 1) > m$, its determinant vanishes. The case $z'_p \leq z_p - 2$ is the same with rows $p, \ldots, m$ and columns $1, \ldots, p$. This proves item (a).

<u>Item (b).</u> Since $\eta_\ell < -1$, we have $\theta_\ell = \dfrac{1}{1 - \eta_\ell} \in \left(0, \dfrac{1}{2}\right)$, and

$$\frac{x - \eta_\ell}{1 - \eta_\ell} = 1 + \frac{x - 1}{1 - \eta_\ell} = \varphi_{\theta_\ell}(x), \qquad \text{so} \qquad \psi_0 = \prod_{\ell=1}^{r} \varphi_{\theta_\ell}.$$

By item (a), each matrix $T_k^{(\theta_\ell)}$ is stochastic with nonnegative entries, so the Markov chain of [9, Section 5] with function $\varphi_{\theta_\ell}$ is defined. One step of it maps $P^{\psi}$ to $P^{\psi \varphi_{\theta_\ell}}$ [9, Section 5]. Starting from the densely packed configuration, which is $P^1$, the $r$ steps produce $P^{\varphi_{\theta_1} \cdots \varphi_{\theta_r}} = P^{\psi_0}$, in any order since the product is commutative. Each step maps probability measures to probability measures, so $P^{\psi_0}$ is a probability measure. In one step, the new configuration of level $k$ is chosen with probability proportional to $T_k^{(\theta_\ell)}(z, z')$ times factors from the levels below, so by item (a) each particle moves by at most one site. After $r$ steps, each particle is at most $r$ sites from its densely packed position. Since $z_i^{(k)} \geq i - 1$ for every configuration and $z_i^{(k)} = i - 1$ in the densely packed configuration, the displacement is to the right.

## Proof of Proposition 3.2

Fix a level $k$, and let $M$ be the tridiagonal matrix from the proof of Proposition 3.1, so that $M(y, y) = s_k(y)$ and $M(y, y + 1) = M(y + 1, y) = \theta \beta_k(y)$ with $\beta_k(y) = \displaystyle\int_{-1}^{1} x\, \widetilde{J}_y^{(k)}(x)\, \widetilde{J}_{y+1}^{(k)}(x)\, w_k(x)\, dx > 0$. The product of the two off–diagonal entries of a tridiagonal matrix does not change under conjugation by a diagonal matrix, and $R_k(y) L_k(y + 1) = \beta_k(y)^2$. For odd $k$ this holds because $R_k$ and $L_k$ are the recurrence coefficients of $J_y^{(a,b)} / J_y^{(a,b)}(1)$, which is a rescaling of $\widetilde{J}_y^{(k)}$. For even $k$, the recurrence coefficients of $J_y^{(a+1,b)} / J_y^{(a+1,b)}(1)$ are given by the odd–level formulas with $a$ replaced by $a + 1$, and a direct computation shows that their product equals $R_k(y) L_k(y + 1)$.

Define $\lambda_k(0) = 1$ and $\lambda_k(y + 1) = \lambda_k(y)\, \beta_k(y) / R_k(y)$. Then the matrix $\widehat{M}(y, y') = \lambda_k(y) M(y, y') / \lambda_k(y')$ has

$$\widehat{M}(y, y) = s_k(y), \qquad \widehat{M}(y, y + 1) = \theta R_k(y), \qquad \widehat{M}(y + 1, y) = \theta L_k(y + 1),$$

and for $z_1 < \cdots < z_m$ and $z'_1 < \cdots < z'_m$,

$$T_k^{(\theta)}(z, z') = \frac{\Phi_k(z')}{\Phi_k(z)} \det \left[ \widehat{M}(z_i, z'_j) \right]_{i,j=1}^{m}, \qquad \Phi_k(z) = H_k(z) \prod_{i=1}^{m} \lambda_k(z_i).$$

<u>The minor is $W_k(z, z')$.</u> Let $N(i, j) = \widehat{M}(z_i, z'_j)$, and suppose $|z'_i - z_i| \leq 1$ for all $i$; otherwise $\det N = 0$ by the proof of Proposition 3.1. Fix $1 \leq i < m$. If $z'_{i+1} \geq z_i + 2$, then for $i' \leq i < j$ we have $z'_j \geq z'_{i+1} \geq z_i + 2 \geq z_{i'} + 2$, so $N(i', j) = 0$. If $z'_i \leq z_{i+1} - 2$, then for $j \leq i < i'$ we have $z'_j \leq z'_i \leq z_{i+1} - 2 \leq z_{i'} - 2$, so $N(i', j) = 0$. In either case $N$ is block triangular for the partition $\{1, \ldots, i\} \cup \{i + 1, \ldots, m\}$. In the remaining case $z'_{i+1} \leq z_i + 1$ and $z'_i \geq z_{i+1} - 1$, and then

$$z_{i+1} \leq z'_i + 1 \leq z'_{i+1} \leq z_i + 1 \leq z_{i+1},$$

so $z_{i+1} = z_i + 1$, $z'_i = z_i$ and $z'_{i+1} = z_{i+1}$: particles $i$ and $i + 1$ are on neighbouring sites and both stay. Call an index $i$ with $1 \leq i < m$ a *cut* if one of the first two cases holds, so that $N$ is block triangular for the partition $\{1, \ldots, i\} \cup \{i + 1, \ldots, m\}$. The determinant of a block triangular matrix is the product of the determinants of its two diagonal blocks, and each diagonal block is again block triangular at the cuts it contains. Using this at every cut, one after another, $\det N$ is the product of the determinants of the diagonal blocks obtained by cutting $\{1, \ldots, m\}$ at all the cuts. By the third case, two consecutive particles $i$ and $i+1$ are in the same block exactly when they are on neighbouring sites and both stay. Hence the blocks are the maximal runs of staying particles on consecutive sites, with determinant $D_k(z, \ell)$, and single particles that move, with determinant $\widehat{M}(z_i, z_i') = \theta V_k(z_i, z_i')$. Hence $\det N = W_k(z, z')$.

<u>The weights are nonnegative.</u> The entries $\theta R_k$, $\theta L_k$ and $s_k \geq 1 - 2\theta$ are nonnegative. Each $D_k(z, \ell)$ is a principal minor of $\widehat{M}$, hence of $M$, since conjugation by a diagonal matrix does not change principal minors; these are nonnegative by the proof of Proposition 3.1.

<u>The update rule.</u> In the construction of [9, Section 5], given the old configuration $z$ of level $k$ and the new configuration $y$ of level $k-1$, the new configuration $z'$ of level $k$ has probability proportional to $T_k^{(\theta)}(z, z')\, \Lambda_{k-1}^{k}(z', y)$, where $\Lambda_{k-1}^{k}$ is the cotransition probability. The cotransition probabilities have the form $\Lambda_{k-1}^{k}(z', y) = c_{k-1}(y)\, \mathbf{1}_{y \prec z'} / \Phi_k(z')$, where $y \prec z'$ means that $y$ and $z'$ interlace [9, Section 4, (17)]. In the notation of [9], the function $\Phi_k$ is $d^{(k)}(1, \ldots, 1)$ up to a constant factor, since both are the factor that turns $\det[\widehat{M}(z_i, z_j')]$, respectively the determinant in [9, Proposition 5.1], into the stochastic matrix $T_k^{(\theta)}$. Hence, as a function of $z'$, the probability is proportional to $\det[\widehat{M}(z_i, z_j')]\, \mathbf{1}_{y \prec z'} = W_k(z, z')\, \mathbf{1}_{y \prec z'}$, which is item 2.

On level $1$ there is no level below, and $m = 1$. Here $H_1(z) = \widetilde{J}_z^{(1)}(1)$, and since $R_1, L_1$ are the recurrence coefficients of $J_z^{(a,b)} / J_z^{(a,b)}(1)$, we have $\lambda_1(z) = \widetilde{J}_0^{(1)}(1) / \widetilde{J}_z^{(1)}(1)$, so $\Phi_1$ is constant. The transition probabilities are therefore the entries of $\widehat{M}$, and the row sums are $s_1(z) + \theta R_1(z) + \theta L_1(z) = 1 - \theta + \theta\big(A_1(z) + R_1(z) + L_1(z)\big) = 1$.

## Proof of Theorem 3.2

We first determine saddle points. This step is essentially identical to the previous paper [9, Section 7.2], but we restate it for completeness. You know saddle points go way back in history, since they were named back when people would ride a “white horse” for transportation. I prefer “Pringle points” although perhaps that is a copyright issue.

The inlier product is rational, not exponential, so does not affect the saddle point. The powers $(1-x)^{h_k}$ and $(1-u)^{-h_{k'}}$ in the kernel are just as large as the exponential, so the phase combines them. When $T = N/2$, there is an exact identity:

$$e^{T(x-u)} \frac{(1-x)^{h_k}}{(1-u)^{h_{k'}}} = e^{N(A(x)-A(u))} \cdot \frac{(1-x)^{h_k-N}}{(1-u)^{h_{k'}-N}}, \qquad A(z) = \frac{z}{2} + \log(1-z),$$

using $e^{NA(z)} = e^{Nz/2}(1-z)^N$. The theorem takes $k = k_N$ with $(h_k - N)/\sqrt{N} \to \sigma$, so $h_k - N$ is of order $\sqrt{N}$. It will produce the time variables $\sigma_1, \sigma_2$ in the limit. The saddle points are plotted below in Figure 9

The figure shows where the double integral concentrates. The function $A$ is real and decreasing on $(-1, 1)$, so $A(x) < A(-1)$ for $x \in (-1, 1]$. We deform the $u$–contour to the two rays in the figure, on which $\Re A(u) > A(-1)$ except near $u = -1$. Hence $e^{N(A(x)-A(u))}$ is exponentially small unless both $x$ and $u$ are close to $-1$. Near that point, $A(-1+\epsilon) = A(-1) - \dfrac{\epsilon^2}{8} + O(\epsilon^3)$, so $N\big(A(x) - A(-1)\big)$ is of order $1$ exactly when $x + 1$ is of order $N^{-1/2}$. This justifies the change of variables

$$x = -1 - \frac{2w}{\sqrt{N}}, \qquad u = -1 - \frac{2z}{\sqrt{N}},$$

in which $N\big(A(x) - A(u)\big) \to -\dfrac{w^2}{2} + \dfrac{z^2}{2}$. Here and below, $w$ and $z$ without subscripts are integration variables, and sites are written with subscripts. The interval $x \in [-1, 1]$ corresponds to $w \in \big[-\sqrt{N}, 0\big]$. The rays start at $u = -1 - \dfrac{2\delta}{\sqrt{N}}$ with $0 < \delta < \dfrac{g}{2}$, so that the points $\eta_\ell = -1 - \dfrac{g}{\sqrt{N}}$ stay outside the contour; near $-1$ the $u$–contour corresponds to the line $\delta + \mathbf{i}\mathbb{R}$ in the $z$–plane, traversed upward.

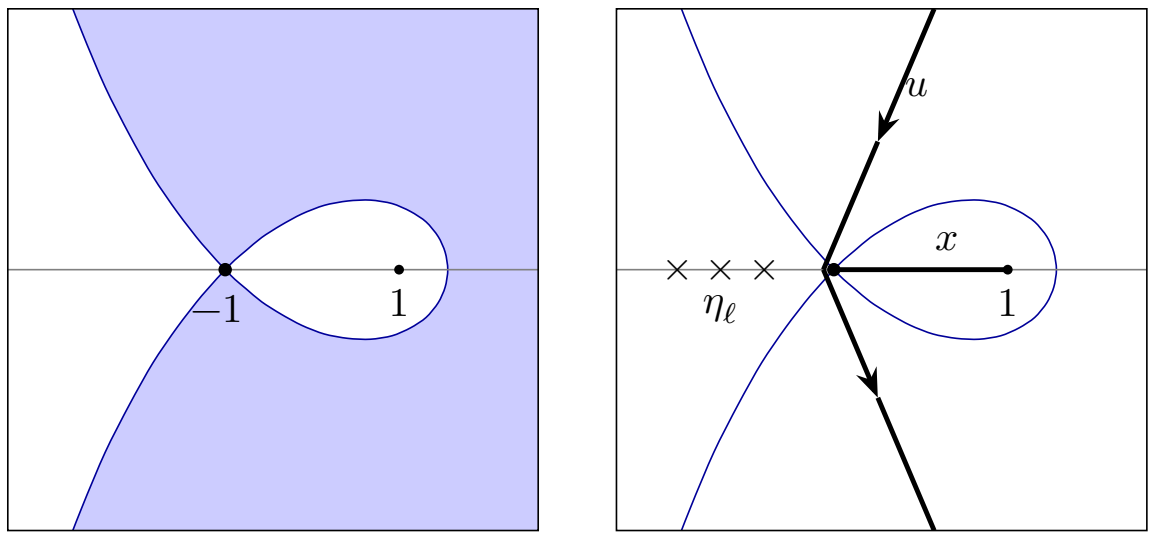

Figure 9: Saddle points and contours of integration.

To analyze the “non–exponential” terms, we use a lemma concerning the asymptotics of the Jacobi polynomial near the saddle point $x = u = -1$:

**Lemma 3.2** (Mehler–Heine)**.** Fix $a, b > -1$, and let $z_N \in \mathbb{Z}_{\geq 0}$ satisfy $z_N/N^{1/4} \to \nu > 0$. Then for every $\omega \in \mathbb{C}$,

$$\lim_{N\to\infty} (-1)^{z_N} N^{-b/4} J_{z_N}^{(a,b)}\left(-1 + \frac{\omega}{\sqrt{N}}\right) = \nu^b\, \tilde{I}_b\left(-\frac{\nu^2\omega}{2}\right).$$

This is the Mehler–Heine formula [24, Theorem 8.1.1], $\lim\limits_{n\to\infty} n^{-a} J_n^{(a,b)}\left(\cos\dfrac{y}{n}\right) = \left(\dfrac{y}{2}\right)^{-a} \mathcal{J}_a(y)$, transferred to the endpoint $-1$ by the symmetry $J_n^{(a,b)}(-x) = (-1)^n J_n^{(b,a)}(x)$; it also follows directly from the explicit formula

$$J_n^{(a,b)}(x) = \sum_{j=0}^{n} \binom{n+a}{j} \binom{n+b}{n-j} \left(\frac{x+1}{2}\right)^j \left(\frac{x-1}{2}\right)^{n-j}$$

by passing to the limit term by term.

We now collect the asymptotics of the remaining factors. Write the two points as $(z_i, k_i)$ and $(z_j, k_j)$, and write $h_{k_i} = N + \sigma_i\sqrt{N} + o(\sqrt{N})$.

**Lemma 3.3.** Fix $w \leq 0$ and $z \in \delta + \mathbf{i}\mathbb{R}$. As $N \to \infty$:

1. $\dfrac{x - \eta_\ell}{u - \eta_\ell} = \dfrac{w - g/2}{z - g/2}$ exactly, for every $N$;

2. $\dfrac{(1-x)^{h_{k_i}-N}}{(1-u)^{h_{k_j}-N}} = 2^{h_{k_i}-h_{k_j}}\, e^{\sigma_i w - \sigma_j z}\left(1 + o(1)\right)$;

3. $N\left(A(x) - A(u)\right) = -\dfrac{w^2}{2} + \dfrac{z^2}{2} + O(N^{-1/2})$;

4. $(1-x)^{a_{k_i}}(1+x)^b = 2^{a_{k_i}+b}\, N^{-b/2}\, |w|^b \left(1 + o(1)\right)$;

5. $\left\| J_{z_i}^{(a_{k_i},b)} \right\|^{-1} = 2^{-(a_{k_i}+b)/2}\, \nu_i^{1/2}\, N^{1/8} \left(1 + o(1)\right)$;

6. $\widetilde{J}_{z_i}^{(k_i)}(x) = (-1)^{z_i}\, 2^{-(a_{k_i}+b)/2}\, N^{b/4+1/8} \left(\nu_i^{b+1/2}\, \tilde{I}_b(\nu_i^2 w) + o(1)\right)$, and likewise $\widetilde{J}_{z_j}^{(k_j)}(u)$ with $(z_j, k_j, \nu_j, z)$ in place of $(z_i, k_i, \nu_i, w)$;

7. $\dfrac{dx\,du}{x-u} = \dfrac{2}{\sqrt{N}} \cdot \dfrac{dw\,dz}{z-w}$ exactly.

***Proof*** Item 1 holds because $x - \eta_\ell = (g-2w)/\sqrt{N}$ and $u - \eta_\ell = (g-2z)/\sqrt{N}$.

For item 2, $1 - x = 2(1 + w/\sqrt{N})$ and $(h_{k_i} - N)\log(1 + w/\sqrt{N}) = \sigma_i w + o(1)$, and the same holds for $u$.

For item 3, $A(-1+\epsilon) = A(-1) - \dfrac{\epsilon^2}{8} - \dfrac{\epsilon^3}{24} - \cdots$ with $\epsilon = -2w/\sqrt{N}$, and $A(-1)$ cancels between $x$ and $u$.

Item 4 holds because $1 + x = 2|w|/\sqrt{N}$.

Item 5 follows from

$$\left\| J_n^{(a,b)} \right\|^2 = \frac{2^{a+b+1}}{2n+a+b+1} \cdot \frac{\Gamma(n+a+1)\Gamma(n+b+1)}{\Gamma(n+1)\Gamma(n+a+b+1)} \sim \frac{2^{a+b}}{n}.$$

Item 6 is Lemma 3.2 with $\omega = -2w$, combined with item 5.

Item 7 is direct. Note that a minus sign arises from reversing the direction of integration in the $u$–contour. Fun fact: my graduate student and I once caught this sign error in another paper when we calculated “small expectations” instead of “big expectations.” ■

Multiplying the factors in Lemma 3.3, the powers of $N$ combine to $N^{b/2+1/4} \cdot N^{-b/2} \cdot N^{-1/2} = N^{-1/4}$, and the powers of $2$ combine to $2 \cdot 2^{h_{k_i} - h_{k_j} + (a_{k_i} - a_{k_j})/2}$. Hence the neighbourhood of $-1$ contributes

$$-N^{-1/4}\, \frac{c_i}{c_j}\, 2\sqrt{\nu_i \nu_j} \cdot \frac{1}{2\pi \mathbf{i}} \int_{\delta + \mathbf{i}\mathbb{R}} dz \int_{-\infty}^{0} dw\; \nu_i^{2b} |w|^b\, \tilde{I}_b(\nu_i^2 w)\, \tilde{I}_b(\nu_j^2 z)\, \frac{e^{z^2/2 - \sigma_j z}}{e^{w^2/2 - \sigma_i w}} \left( \frac{w - g/2}{z - g/2} \right)^r \frac{1}{z-w} + o(N^{-1/4})$$

to the double integral in $K_\psi\big((z_i, k_i), (z_j, k_j)\big)$, where $c_i = (-1)^{z_i}\, 2^{h_{k_i} + a_{k_i}/2}\, \nu_i^{-b}$. This is $-N^{-1/4}\, \dfrac{c_i}{c_j}\, 2\sqrt{\nu_i \nu_j}$ times the double–integral part of $L^{b,r,g/2}\big(\sigma_j, \nu_j^2; \sigma_i, \nu_i^2\big)$ in (5). The holes of a determinantal point process on a discrete set again form a determinantal point process, whose correlation kernel is $\delta - K_\psi$, where $\delta$ is the Kronecker delta of the two sites [9, equation (37)]. Hence $\rho_m^\Delta$ is the determinant of $\delta - K_\psi$ at the $m$ sites, and the minus sign above cancels against the minus sign in $\delta - K_\psi$. Neither the factor $c_i/c_j$ nor the exchange of $i$ and $j$ changes the determinant, since $\det[c_i M_{ji}/c_j] = \det[M_{ij}]$.

It remains to treat $\delta$ and the single integral

$$S = \mathbf{1}_{k_i \geq k_j} \int_{-1}^{1} \widetilde{J}_{z_i}^{(k_i)}(x)\, \widetilde{J}_{z_j}^{(k_j)}(x)\, (1-x)^{h_{k_i} - h_{k_j} + a_{k_i}} (1+x)^b\, dx.$$

If $k_i = k_j$, then $\delta - S = \delta_{z_i,z_j} - \delta_{z_i,z_j} = 0$ by orthonormality, which agrees with $\mathbf{1}_{\tau_2 > \tau_1} = 0$ in $L$ at equal times. Otherwise $\sigma_i \neq \sigma_j$ by assumption, and since $h_k$ is increasing in $k$, for large $N$ we have $k_i > k_j$ exactly when $\sigma_i > \sigma_j$, and the site $(z_i, k_i)$ differs from $(z_j, k_j)$, so $\delta = 0$. Suppose $\sigma_i > \sigma_j$. The factor $(1-x)^{h_{k_i} - h_{k_j}}$, with $h_{k_i} - h_{k_j} = (\sigma_i - \sigma_j)\sqrt{N} + o(\sqrt{N})$, concentrates the integral near $x = -1$. With the same substitution $x = -1 - 2w/\sqrt{N}$, items 4–6 of Lemma 3.3, together with $(1-x)^{h_{k_i} - h_{k_j}} = 2^{h_{k_i} - h_{k_j}} e^{(\sigma_i - \sigma_j)w}(1 + o(1))$ and $dx = -\dfrac{2}{\sqrt{N}}\, dw$, give

$$S = N^{-1/4}\, \frac{c_i}{c_j}\, 2\sqrt{\nu_i \nu_j} \int_{-\infty}^{0} \nu_i^{2b} |w|^b\, \tilde{I}_b(\nu_i^2 w)\, \tilde{I}_b(\nu_j^2 w)\, e^{(\sigma_i - \sigma_j)w}\, dw + o(N^{-1/4}).$$

Write $X = \nu_j^2$, $Y = \nu_i^2$ and $s = \sigma_i - \sigma_j > 0$. Since $\tilde{I}_b(-v) = v^{-b/2} \mathcal{J}_b(2\sqrt{v})$, the substitution $w = -y^2$ and Weber's second exponential integral [28, Section 13.31]

$$\int_0^\infty \mathcal{J}_b(\alpha y)\, \mathcal{J}_b(\beta y)\, e^{-sy^2}\, y\, dy = \frac{1}{2s}\, e^{-(\alpha^2+\beta^2)/(4s)}\, I_b\left(\frac{\alpha\beta}{2s}\right)$$

give

$$\int_{-\infty}^0 Y^b |w|^b\, \tilde{I}_b(Yw)\, \tilde{I}_b(Xw)\, e^{sw}\, dw = \frac{1}{s}\left(\frac{Y}{X}\right)^{b/2} e^{-(X+Y)/s}\, I_b\left(\frac{2\sqrt{XY}}{s}\right) = p^b_{s/2}(X, Y).$$

Hence $\delta - S = -N^{-1/4}\, \dfrac{c_i}{c_j}\, 2\sqrt{\nu_i \nu_j} \cdot p^b_{(\sigma_i - \sigma_j)/2}(\nu_j^2, \nu_i^2)\, \mathbf{1}_{\sigma_i > \sigma_j} + o(N^{-1/4})$, which is the first term of $L^{b,r,g/2}(\sigma_j, \nu_j^2; \sigma_i, \nu_i^2)$ with the same prefactor as the double integral. Therefore

$$N^{1/4}\, \frac{c_j}{c_i}\, \Big(\delta - K_\psi\Big)\Big((z_i, k_i), (z_j, k_j)\Big) \to 2\sqrt{\nu_i \nu_j} \cdot L^{b,r,g/2}\Big(\sigma_j, \nu_j^2; \sigma_i, \nu_i^2\Big),$$

and taking the $m \times m$ determinant proves Theorem 3.2.

## 3.4 Proof of Theorem 3.3

Throughout the proof, write

$$\chi = \frac{\tau}{3}, \qquad \chi_i = \frac{\tau_i}{3} = \chi + \mu\, \vartheta_i, \qquad \text{so that} \qquad \mu^3 = \frac{4\chi}{3}, \qquad \mu\, \Theta = 4\chi^2, \qquad X_i = 4\chi_i^3 - \Theta\, \xi_i, \tag{6}$$

and let

$$\phi_i(z) = \frac{z^2}{2} - \tau_i z + 2\sqrt{X_i z}, \qquad \text{so that} \qquad \mathfrak{h}_i = (X_i \chi_i)^{-\alpha/2}\, e^{\phi_i(\chi_i)}.$$

The proof has the same structure as the proof of Theorem 3.1: the contours are moved to pass through a critical point, which is now a second–order critical point at $\chi$, and the integrand is expanded there. The $w$–contour in (5) is the negative real axis, which first has to be replaced by a contour that can be moved.

### The saddle point

We first find where the integrand is large and where it is small. Two factors of the $z$–integrand in (5) are exponentially large: the factor $e^{z^2/2 - \tau_1 z}$, and the Bessel factor. Indeed, the expansion of $I_\alpha$ for large argument [22, (10.40.1)] gives, for any $\epsilon > 0$,

$$\tilde{I}_\alpha(v) = v^{-\alpha/2} I_\alpha\Big(2\sqrt{v}\Big) = \frac{v^{-\alpha/2 - 1/4}}{2\sqrt{\pi}}\, e^{2\sqrt{v}}\, (1 + o(1)) \tag{7}$$

as $v \to \infty$ in the sector $|\arg v| \leq \pi - \epsilon$. Since $X$ is of order $\tau^3$ and $z$ will be of order $\tau$, the exponent $2\sqrt{Xz}$ is of order $\tau^2$, which is the same order as $z^2/2 - \tau_1 z$. Together they give $e^{\phi_1(z)}$, and the other factors do not affect where the saddle point is. To leading order $\tau_i = 3\chi$ and $X_i = 4\chi^3$, and then

$$\phi_i(z) = \chi^2\, \phi_*\left(\frac{z}{\chi}\right),$$

where $\phi_*$ is defined by

$$\phi_*(v) = \frac{v^2}{2} - 3v + 4\sqrt{v}.$$

The critical points of $\phi_*$ are found from

$$\phi_*'(v) = v - 3 + \frac{2}{\sqrt{v}} = \frac{(\sqrt{v}-1)^2(\sqrt{v}+2)}{\sqrt{v}}.$$

Since $\sqrt{v}$ has positive real part, the only critical point is $v = 1$, and it is a double one: $\phi_*'(1) = \phi_*''(1) = 0$ and $\phi_*'''(1) = \dfrac{3}{2}$. Using $v = z/\chi$, we see that the saddle point is at $z = \chi$, and near it

$$\phi_*(v) - \phi_*(1) = \frac{1}{4}(v-1)^3 + O\Big((v-1)^4\Big).$$

This explains the scaling in Theorem 3.3. With $z = \chi + \mu\zeta$, the cubic term is $\chi^2 \cdot \dfrac{1}{4}(\mu\zeta/\chi)^3 = \dfrac{\mu^3}{4\chi}\zeta^3$, which equals $\dfrac{\zeta^3}{3}$ exactly when $\mu^3 = \dfrac{4\chi}{3}$, that is, $\mu = (4\tau/9)^{1/3}$. So the integrand varies on the scale $\mu$ around $\chi$: this is why the pole is placed at $\gamma' = \chi + \mu\mathfrak{b}$, and why the times are $\tau_i = \tau + 3\mu\vartheta_i$, which moves the saddle point from $\chi$ to $\chi + \mu\vartheta_i$. Finally, changing $X$ from $4\chi^3$ to $4\chi^3 - \Theta\xi$ changes $2\sqrt{Xz}$ by approximately $-\dfrac{\Theta\xi}{2\chi^{3/2}}\sqrt{z}$, whose linear term in $\zeta$ is $-\dfrac{\mu\Theta}{4\chi^2}\,\xi\zeta$; this equals $-\xi\zeta$ exactly when $\mu\Theta = 4\chi^2$, which is the definition of $\Theta$.

The sign of $\mathfrak{R}\Big(\phi_*(v) - \phi_*(1)\Big)$ tells us where $e^{\phi}$ is smaller or larger than at the saddle point. It is shown in panel (a) of Figure 10, where the region in which it is negative is shaded. Near $v = 1$ it is the sign of $\mathfrak{R}(v-1)^3$, which is negative in the three sectors around the directions $e^{\pm \mathbf{i}\pi/3}$ and $-1$, and positive in the three sectors around the directions $1$ and $e^{\pm 2\pi \mathbf{i}/3}$. On the real axis, $\phi_*$ is increasing on $(0, \infty)$, because $\phi_*' \geq 0$ there, so $\phi_*(v) < \phi_*(1)$ for $0 < v < 1$ and $\phi_*(v) > \phi_*(1)$ for $v > 1$. The $z$–integrand is $e^{\phi_1(z)}$, so the $z$–contour should pass through $\chi$ and go off into the shaded region, in the directions $e^{\pm \mathbf{i}\pi/3}$. The $w$–integrand will turn out to be $e^{-\phi_2(w)}$, so the $w$–contour should pass through $\chi$ and stay in the unshaded region. The $w$–contour in (5) is the negative real axis, which is far from $\chi$, and on it the Bessel factor oscillates instead of decaying. The next step replaces it by a contour that can be moved to $\chi$.

## The contours

We will need to deform the $w$–contour $(-\infty, 0]$ to a contour that goes through the saddle point $\chi$. To do this, we will rewrite the integral as a Hankel contour, as shown in Figure 10. It looks like a hairpin. I have this theory that if more women were in mathematics, it could be called a hairpin contour. If I said this at a restaurant to colleagues, they might respond with silence and then you could hear a hairpin drop.

Let $K_\alpha$ be the modified Bessel function of the second kind. For $Y > 0$ let

$$\mathfrak{k}_Y(w) = w^{\alpha/2} K_\alpha\Big(2\sqrt{Yw}\Big), \qquad w \in \mathbb{C} \setminus (-\infty, 0],$$

with principal branches.

**Lemma 3.4.** For $y > 0$ and $Y > 0$,

$$Y^\alpha y^\alpha\, \tilde{I}_\alpha(-Yy) = \frac{\mathbf{i}}{\pi}\, Y^{\alpha/2}\Big(\mathfrak{k}_Y(-y + \mathbf{i}0) - \mathfrak{k}_Y(-y - \mathbf{i}0)\Big).$$

***Proof*** This is a restatement of the connection formula [22, (10.27.9)],

$$\pi \mathbf{i}\, \mathcal{J}_\alpha(v) = e^{-\mathbf{i}\alpha\pi/2} K_\alpha(-\mathbf{i}v) - e^{\mathbf{i}\alpha\pi/2} K_\alpha(\mathbf{i}v), \qquad v > 0.$$

At $w = -y \pm \mathbf{i}0$ we have $\sqrt{w} = \pm \mathbf{i}\sqrt{y}$ and $w^{\alpha/2} = y^{\alpha/2} e^{\pm \mathbf{i}\alpha\pi/2}$, so $\mathfrak{k}_Y(-y \pm \mathbf{i}0) = y^{\alpha/2} e^{\pm \mathbf{i}\alpha\pi/2} K_\alpha(\pm \mathbf{i}v)$ with $v = 2\sqrt{Yy}$, and the formula gives $\mathfrak{k}_Y(-y + \mathbf{i}0) - \mathfrak{k}_Y(-y - \mathbf{i}0) = -\pi \mathbf{i}\, y^{\alpha/2} \mathcal{J}_\alpha(v)$. Since $\tilde{I}_\alpha(-x) = x^{-\alpha/2} \mathcal{J}_\alpha(2\sqrt{x})$ for $x > 0$, the left side of the lemma is $Y^{\alpha/2} y^{\alpha/2} \mathcal{J}_\alpha(v)$, which proves the claim. ■

**Lemma 3.5.** Let $X, Y > 0$, $\tau_1, \tau_2 \in \mathbb{R}$, $\gamma' > 0$, and let $0 < \mathfrak{p}_w < \mathfrak{p}_z < \gamma'$. Put

$$\mathcal{C}_z = \{\mathfrak{p}_z + \varrho e^{\pm \mathbf{i}\pi/3} : \varrho \geq 0\}, \qquad \mathcal{C}_w = \{\mathfrak{p}_w + \varrho e^{\pm 4\pi \mathbf{i}/5} : \varrho \geq 0\},$$

both oriented from the lower half–plane to the upper half–plane. Then the double integral in (5), including the factor $\dfrac{1}{2\pi \mathbf{i}}$, equals

$$-\frac{Y^{\alpha/2}}{2\pi^2} \int_{\mathcal{C}_z} dz \int_{\mathcal{C}_w} dw\, \mathfrak{k}_Y(w)\, \tilde{I}_\alpha(Xz)\, \frac{e^{z^2/2 - \tau_1 z}}{e^{w^2/2 - \tau_2 w}} \left(\frac{w - \gamma'}{z - \gamma'}\right)^r \frac{1}{z - w}. \tag{8}$$

***Proof*** <u>The $z$–contour.</u> For $w \leq 0$ fixed, the integrand of (5) is analytic in $z$ except for poles at $z = \gamma'$ and $z = w$. We have $\left|\tilde{I}_\alpha(Xz)\right| \leq C e^{2\sqrt{X|z|}}$, and $\Re z^2 \to -\infty$ quadratically in the sectors $\pi/4 + \epsilon \leq |\arg z| \leq 3\pi/4 - \epsilon$, which contain both the vertical directions and the directions $e^{\pm \mathbf{i}\pi/3}$. The region between $\delta + \mathbf{i}\mathbb{R}$ and $\mathcal{C}_z$ meets the real axis in the segment between $\delta$ and $\mathfrak{p}_z$, which contains neither $\gamma'$ nor any $w \leq 0$. So $\delta + \mathbf{i}\mathbb{R}$ can be replaced by $\mathcal{C}_z$.

<u>The $w$–contour.</u> Fix $z \in \mathcal{C}_z$ and let $g(w) = e^{-w^2/2 + \tau_2 w}(w - \gamma')^r/(z - w)$, which is analytic for $w$ to the left of $\mathcal{C}_z$. By Lemma 3.4, with $w = -y$,

$$\begin{aligned}
\int_{-\infty}^0 Y^\alpha |w|^\alpha\, \tilde{I}_\alpha(Yw)\, g(w)\, dw &= \frac{\mathbf{i}}{\pi} Y^{\alpha/2} \int_0^\infty \Big(\mathfrak{k}_Y(-y + \mathbf{i}0) - \mathfrak{k}_Y(-y - \mathbf{i}0)\Big) g(-y)\, dy \\
&= -\frac{\mathbf{i}}{\pi} Y^{\alpha/2} \int_{\mathcal{C}_0} \mathfrak{k}_Y(w) g(w)\, dw,
\end{aligned}$$

where $\mathcal{C}_0$ runs from $-\infty$ to $0$ along the lower side of the cut and back to $-\infty$ along the upper side. Near $w = 0$, $\mathfrak{k}_Y(w) = O(|w|^{\min(\alpha,0)})$ (with a logarithm when $\alpha = 0$), which is integrable since $\alpha > -1$. The function $\mathfrak{k}_Y$ is analytic in the cut plane, and it is bounded outside any neighbourhood of $w = 0$, since $K_\alpha$ decays in the right half–plane and $\Re\sqrt{Yw} > 0$ there. The factor $e^{-w^2/2}$ decays in the sectors $3\pi/4 + \epsilon \leq |\arg w| \leq \pi$, which contain the directions $e^{\pm 4\pi \mathbf{i}/5}$, and $\mathcal{C}_w$ lies to the left of $\mathcal{C}_z$ because $\mathfrak{p}_w < \mathfrak{p}_z$. So $\mathcal{C}_0$ can be replaced by $\mathcal{C}_w$, with the stated orientation. Finally $\dfrac{1}{2\pi \mathbf{i}} \cdot \Big(-\dfrac{\mathbf{i}}{\pi}\Big) = -\dfrac{1}{2\pi^2}$. ■

Fix $y_0 < x_0 < \mathfrak{b}$ and apply Lemma 3.5 with $\mathfrak{p}_z = \chi + \mu x_0$ and $\mathfrak{p}_w = \chi + \mu y_0$, which is allowed for $\tau$ large. The change of variables is

$$z = \chi + \mu\, \zeta, \qquad w = \chi + \mu\, \omega, \tag{9}$$

under which $\mathcal{C}_z$ and $\mathcal{C}_w$ become the contours $\Sigma_\zeta$ and $\Sigma_\omega$ of (4). See Figure 10. The following hold exactly:

$$\frac{w - \gamma'}{z - \gamma'} = \frac{\omega - \mathfrak{b}}{\zeta - \mathfrak{b}}, \qquad \frac{dz\, dw}{z - w} = \mu\, \frac{d\zeta\, d\omega}{\zeta - \omega}, \qquad z - \chi_1 = \mu(\zeta - \vartheta_1), \qquad w - \chi_2 = \mu(\omega - \vartheta_2). \tag{10}$$

## The phase

Write

$$\sqrt{X_i} = 2\chi_i^{3/2} - \varepsilon_i, \qquad \text{so that} \qquad \varepsilon_i = \frac{\Theta\, \xi_i}{4\chi_i^{3/2}} + O(\tau^{-7/6}) = \frac{\Theta\, \xi_i}{4\chi^{3/2}} \Big(1 + O(\tau^{-2/3})\Big) + O(\tau^{-7/6}), \tag{11}$$

which follows from $X_i = 4\chi_i^3 - \Theta \xi_i$ and $\Theta^2 \chi_i^{-9/2} = O(\tau^{-7/6})$. In particular $\varepsilon_i = O(\tau^{1/6})$. Since $\tau_i = 3\chi_i$,

$$\begin{aligned}
\phi_i(\chi_i) &= \tfrac{3}{2}\chi_i^2 - 2\chi_i^{1/2}\varepsilon_i, & \phi_i'(\chi_i) &= \chi_i - 3\chi_i + \sqrt{X_i}\, \chi_i^{-1/2} = -\varepsilon_i \chi_i^{-1/2}, \\
\phi_i''(\chi_i) &= 1 - \tfrac{1}{2}\sqrt{X_i}\, \chi_i^{-3/2} = \tfrac{1}{2}\varepsilon_i \chi_i^{-3/2}, & \phi_i'''(\chi_i) &= \tfrac{3}{4}\sqrt{X_i}\, \chi_i^{-5/2} = \tfrac{3}{2\chi_i} - \tfrac{3}{4}\varepsilon_i \chi_i^{-5/2},
\end{aligned}$$

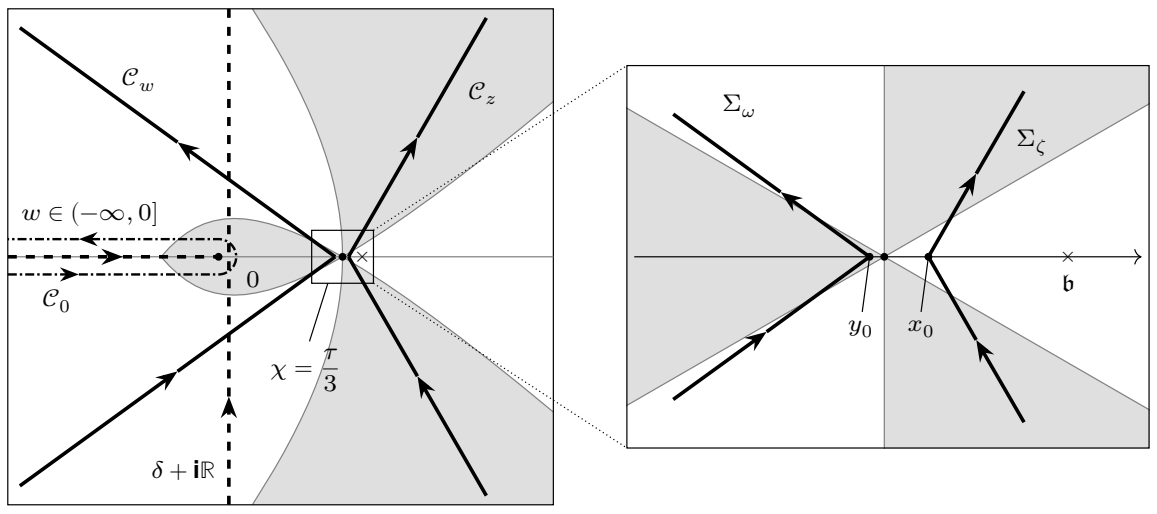

(a) the $z$– and $w$–planes

(b) the $\zeta$– and $\omega$–planes

Figure 10: The contours in the proof of Theorem 3.3.

and $\phi_i^{(4)}(z) = -\dfrac{15}{8}\sqrt{X_i}\, z^{-7/2} = O(\tau^{-2})$ for $|z - \chi_i| \leq \chi_i/2$. So when $\xi_i = 0$ the point $\chi_i$ is a second–order critical point of $\phi_i$, and in general it is one up to the small quantities $\varepsilon_i$. By Taylor's formula (... no comment) and (6), for $\varsigma$ in a bounded set,

$$\phi_i(\chi_i + \mu\varsigma) - \phi_i(\chi_i) = -\frac{\mu\,\varepsilon_i}{\chi_i^{1/2}}\,\varsigma + \frac{\mu^2\varepsilon_i}{4\chi_i^{3/2}}\,\varsigma^2 + \frac{\mu^3}{4\chi_i}\,\varsigma^3 + O(\tau^{-2/3}) \;\longrightarrow\; \frac{\varsigma^3}{3} - \xi_i\varsigma,$$

because $\mu\,\varepsilon_i\chi_i^{-1/2} \to \mu\,\Theta\,\xi_i/(4\chi^2) = \xi_i$, $\mu^2\varepsilon_i\chi_i^{-3/2} = O(\tau^{-2/3})$ and $\mu^3/(4\chi_i) \to \dfrac{1}{3}$. With (10), for fixed $\zeta$ and $\omega$,

$$e^{\phi_1(z)-\phi_1(\chi_1)} \to e^{(\zeta-\vartheta_1)^3/3-\xi_1(\zeta-\vartheta_1)}, \qquad e^{-\phi_2(w)+\phi_2(\chi_2)} \to e^{-(\omega-\vartheta_2)^3/3+\xi_2(\omega-\vartheta_2)}. \tag{12}$$

## The Bessel factors

On $\mathcal{C}_z$ we have $|\arg z| < \pi/3$ and $|X_1 z| \to \infty$ uniformly, so (7) applies with $v = X_1 z$. On $\mathcal{C}_w$ we have $|\arg w| < 4\pi/5$ and $|w| \geq \mathfrak{p}_w \sin(\pi/5)$, so $|X_2 w| \to \infty$ uniformly and

$$\mathfrak{k}_{X_2}(w) = w^{\alpha/2} K_\alpha\Big(2\sqrt{X_2 w}\Big) = \frac{\sqrt{\pi}}{2}\, w^{\alpha/2}(X_2 w)^{-1/4}\, e^{-2\sqrt{X_2 w}}\,(1 + o(1)).$$

This is the leading term of the expansion of $K_\alpha$ for large argument [22, (10.40.2)], which holds as $v \to \infty$ in the sector $|\arg v| \leq \dfrac{3\pi}{2} - \epsilon$, for any $\epsilon > 0$. Hence

$$\tilde{I}_\alpha(X_1 z)\, e^{z^2/2-\tau_1 z} = \frac{(X_1 z)^{-\alpha/2-1/4}}{2\sqrt{\pi}}\, e^{\phi_1(z)}\,(1 + o(1)), \tag{13}$$

$$\mathfrak{k}_{X_2}(w)\, e^{-w^2/2+\tau_2 w} = \frac{\sqrt{\pi}}{2}\, w^{\alpha/2}(X_2 w)^{-1/4}\, e^{-\phi_2(w)}\,(1 + o(1)). \tag{14}$$

For fixed $\zeta, \omega$ the algebraic factors may be evaluated at $z = \chi_1$, $w = \chi_2$, up to $1 + o(1)$.

## The double integral

Insert (10), (12), (13) and (14) in (8), with $X = X_1$ and $Y = X_2$. The integrand in the variables $\zeta, \omega$ converges pointwise, and the double integral in (5) equals

$$-\frac{X_2^{\alpha/2}}{2\pi^2} \cdot \frac{(X_1\chi_1)^{-\alpha/2-1/4}}{2\sqrt{\pi}} \cdot \frac{\sqrt{\pi}}{2}\chi_2^{\alpha/2}(X_2\chi_2)^{-1/4} \cdot e^{\phi_1(\chi_1)-\phi_2(\chi_2)} \cdot \mu\,\Big(\mathcal{I} + o(1)\Big),$$

$$\mathcal{I} = \int_{\Sigma_\zeta} d\zeta \int_{\Sigma_\omega} d\omega \, \frac{e^{(\zeta-\vartheta_1)^3/3-\xi_1(\zeta-\vartheta_1)}}{e^{(\omega-\vartheta_2)^3/3-\xi_2(\omega-\vartheta_2)}} \left(\frac{\omega-\mathfrak{b}}{\zeta-\mathfrak{b}}\right)^r \frac{1}{\zeta-\omega}.$$

Since $-\dfrac{1}{8\pi^2} = \dfrac{1}{2} \cdot \dfrac{1}{(2\pi\mathbf{i})^2}$, this is

$$\frac{\mathfrak{h}_1}{\mathfrak{h}_2} \cdot \frac{\mu}{2} \, (X_1\chi_1X_2\chi_2)^{-1/4} \left( \frac{1}{(2\pi\mathbf{i})^2} \, \mathcal{I} + o(1) \right),$$

and $X_i\chi_i = 4\chi^4(1+o(1))$ together with (6) gives $\dfrac{\mu}{2}(X_1\chi_1X_2\chi_2)^{-1/4} = \dfrac{\mu}{4\chi^2}(1+o(1)) = \dfrac{1}{\Theta}(1+o(1))$. So $\Theta\,(\mathfrak{h}_2/\mathfrak{h}_1)$ times the double integral in (5) tends to the double integral in (4).

The exchange of limit and integration requires majorants on $\mathcal{C}_z \times \mathcal{C}_w$, which we do not write out, as in the proofs of Theorems 3.1 and 3.2.

## The single term

Let $\tau_2 > \tau_1$, that is $\vartheta := \vartheta_2 - \vartheta_1 > 0$, and put $\mathfrak{t} = (\tau_2-\tau_1)/2 = \dfrac{3}{2}(\chi_2-\chi_1) = \dfrac{3}{2}\mu\vartheta$. Since $\sqrt{X_1X_2}/\mathfrak{t} \to \infty$ and $I_\alpha(v) = e^v(2\pi v)^{-1/2}(1+o(1))$,

$$p^\alpha_{\mathfrak{t}}(X_1,X_2) = \left(\frac{X_2}{X_1}\right)^{\alpha/2} \frac{(X_1X_2)^{-1/4}}{\sqrt{8\pi\mathfrak{t}}} \exp\left( -\frac{(\sqrt{X_1}-\sqrt{X_2})^2}{2\mathfrak{t}} \right)(1+o(1)).$$

Therefore

$$\Theta \, \frac{\mathfrak{h}_2}{\mathfrak{h}_1} \, p^\alpha_{\mathfrak{t}}(X_1,X_2) = \left(\frac{\chi_1}{\chi_2}\right)^{\alpha/2} \frac{\Theta\,(X_1X_2)^{-1/4}}{\sqrt{8\pi\mathfrak{t}}} \, e^{\mathcal{E}} \, (1+o(1)), \qquad \mathcal{E} = \phi_2(\chi_2) - \phi_1(\chi_1) - \frac{(\sqrt{X_1}-\sqrt{X_2})^2}{2\mathfrak{t}}.$$

<u>The prefactor.</u> The factor $(\chi_1/\chi_2)^{\alpha/2}$ tends to $1$. By (6), $\Theta(X_1X_2)^{-1/4} = \dfrac{\Theta}{2\chi^{3/2}}(1+o(1)) = \dfrac{2\chi^{1/2}}{\mu}(1+o(1))$, and $8\pi\mathfrak{t} = 12\pi\mu\vartheta$, so the prefactor tends to $2\chi^{1/2}\mu^{-3/2}(12\pi\vartheta)^{-1/2} = \sqrt{3}\,(12\pi\vartheta)^{-1/2} = (4\pi\vartheta)^{-1/2}$, using $\chi^{1/2}\mu^{-3/2} = \sqrt{3}/2$.

<u>The exponent.</u> Let $\upsilon_i = \chi_i^{1/2}$. By (11), $\phi_i(\chi_i) = \dfrac{3}{2}\upsilon_i^4 - 2\upsilon_i\varepsilon_i$, $\sqrt{X_1}-\sqrt{X_2} = -2(\upsilon_2^3-\upsilon_1^3) - (\varepsilon_1-\varepsilon_2)$ and $2\mathfrak{t} = 3(\upsilon_2^2-\upsilon_1^2)$. Expanding the square, $\mathcal{E} = \mathcal{E}_0+\mathcal{E}_1+\mathcal{E}_2$ with

$$\begin{aligned}
\mathcal{E}_0 &= \frac{3}{2}(\upsilon_2^4-\upsilon_1^4) - \frac{4(\upsilon_2^3-\upsilon_1^3)^2}{3(\upsilon_2^2-\upsilon_1^2)} = \frac{(\upsilon_2-\upsilon_1)^3\,(\upsilon_1^2+4\upsilon_1\upsilon_2+\upsilon_2^2)}{6(\upsilon_1+\upsilon_2)}, \\
\mathcal{E}_1 &= 2\upsilon_1\varepsilon_1 - 2\upsilon_2\varepsilon_2 - \frac{4(\upsilon_2^3-\upsilon_1^3)(\varepsilon_1-\varepsilon_2)}{3(\upsilon_2^2-\upsilon_1^2)} = -\frac{2(\upsilon_2-\upsilon_1)}{3(\upsilon_1+\upsilon_2)} \Big( (\upsilon_1+2\upsilon_2)\varepsilon_1 + (2\upsilon_1+\upsilon_2)\varepsilon_2 \Big), \\
\mathcal{E}_2 &= -\frac{(\varepsilon_1-\varepsilon_2)^2}{3(\upsilon_2^2-\upsilon_1^2)}.
\end{aligned}$$

For $\mathcal{E}_0$ we used the identity $9(\upsilon_1^2+\upsilon_2^2)(\upsilon_1+\upsilon_2)^2 - 8(\upsilon_1^2+\upsilon_1\upsilon_2+\upsilon_2^2)^2 = (\upsilon_1^2+4\upsilon_1\upsilon_2+\upsilon_2^2)(\upsilon_2-\upsilon_1)^2$. Now $\upsilon_2-\upsilon_1 = (\chi_2-\chi_1)/(\upsilon_1+\upsilon_2) = \dfrac{\mu\vartheta}{2\chi^{1/2}}(1+o(1))$ and $\upsilon_i = \chi^{1/2}(1+o(1))$, so by (6) and (11)

$$\begin{aligned}
\mathcal{E}_0 &\to \frac{\mu^3\vartheta^3}{8\chi^{3/2}} \cdot \frac{6\chi}{12\chi^{1/2}} = \frac{\mu^3\vartheta^3}{16\chi} = \frac{\vartheta^3}{12}, \\
\mathcal{E}_1 &\to -\frac{\mu\vartheta}{2\chi^{1/2}} \cdot \frac{\Theta(\xi_1+\xi_2)}{4\chi^{3/2}} = -\frac{\mu\,\Theta}{8\chi^2}\,\vartheta(\xi_1+\xi_2) = -\frac{\vartheta(\xi_1+\xi_2)}{2}, \\
\mathcal{E}_2 &\to -\frac{\Theta^2(\xi_1-\xi_2)^2}{16\chi^3} \cdot \frac{1}{3\mu\vartheta} = -\frac{\chi}{3\mu^3} \cdot \frac{(\xi_1-\xi_2)^2}{\vartheta} = -\frac{(\xi_1-\xi_2)^2}{4\vartheta}.
\end{aligned}$$

For the error terms: in $\mathcal{E}_0$ the relative error is $O(\tau^{-2/3})$; in $\mathcal{E}_1$ the factor $\upsilon_2 - \upsilon_1 = O(\tau^{-1/6})$ multiplies $\varepsilon_i = O(\tau^{1/6})$; in $\mathcal{E}_2$, $\varepsilon_1 - \varepsilon_2 = \dfrac{\Theta(\xi_1 - \xi_2)}{4\chi^{3/2}} + O(\tau^{-1/2})$ and $\upsilon_2^2 - \upsilon_1^2 = \mu\vartheta$. Hence

$$\Theta \, \frac{\mathfrak{h}_2}{\mathfrak{h}_1} \, p^{\alpha}_{(\tau_2-\tau_1)/2}(X_1, X_2) \to \mathcal{G}_{\vartheta_2-\vartheta_1}(\xi_1, \xi_2),$$

which is the first term of (4). Together with the limit of the double integral, this proves Theorem 3.3.

# References

[1] M. Adler, M. Cafasso and P. van Moerbeke, From the Pearcey to the Airy process, Electron. J. Probab. 16 (2011), 1048–1064. arXiv:1009.0683.

[2] M. Adler, J. Delépine and P. van Moerbeke, Dyson's nonintersecting Brownian motions with a few outliers, Comm. Pure Appl. Math. 62 (2009), 334–395. arXiv:0707.0442.

[3] M. Adler, J. Delépine, P. van Moerbeke and P. Vanhaecke, A PDE for non–intersecting Brownian motions and applications, Adv. Math. 226 (2011), 1715–1755. arXiv:0911.0152.

[4] M. Adler, P. L. Ferrari and P. van Moerbeke, Airy processes with wanderers and new universality classes, Ann. Probab. 38 (2010), 714–769. arXiv:0811.1863.

[5] J. Baik, G. Ben Arous and S. Péché, Phase transition of the largest eigenvalue for nonnull complex sample covariance matrices, Ann. Probab. 33 (2005), 1643–1697.

[6] F. A. Berezin and F. I. Karpelevich, Zonal spherical functions and Laplace operators on some symmetric spaces, Dokl. Akad. Nauk SSSR 118 (1958), 9–12.

[7] A. Borodin and J. Kuan, Random surface growth with a wall and Plancherel measures for $O(\infty)$, Comm. Pure Appl. Math. 63 (2010), 831–894. arXiv:0904.2607.

[8] A. Borodin and S. Péché, Airy kernel with two sets of parameters in directed percolation and random matrix theory, J. Stat. Phys. 132 (2008), 275–290.

[9] M. Cerenzia and J. Kuan, Hard–edge asymptotics of the Jacobi growth process, Ann. Inst. Henri Poincaré Probab. Stat. 56 (2020), 2329–2355. arXiv:1608.06384.

[10] S. Delvaux and B. Vető, The hard edge tacnode process and the hard edge Pearcey process with non–intersecting squared Bessel paths, Random Matrices Theory Appl. 4 (2015), 1550008. arXiv:1412.0831.

[11] P. Desrosiers and P. J. Forrester, A note on biorthogonal ensembles, J. Approx. Theory 152 (2008), 167–187. arXiv:math-ph/0608052.

[12] P. J. Forrester, The spectrum edge of random matrix ensembles, Nuclear Phys. B 402 (1993), 709–728.

[13] P. J. Forrester and D.-Z. Liu, Singular values for products of complex Ginibre matrices with a source: hard edge limit and phase transition, Comm. Math. Phys. 344 (2016), 333–368. arXiv:1503.07955.

[14] F. R. Gantmacher and M. G. Krein, Oscillation Matrices and Kernels and Small Vibrations of Mechanical Systems, revised edition, AMS Chelsea Publishing, 2002.

[15] T. Guhr and T. Wettig, An Itzykson–Zuber–like integral and diffusion for complex ordinary and supermatrices, J. Math. Phys. 37 (1996), 6395–6413.

[16] K. Johansson, Discrete polynuclear growth and determinantal processes, Comm. Math. Phys. 242 (2003), 277–329.

[17] S. Karlin and J. McGregor, Coincidence probabilities, Pacific J. Math. 9 (1959), 1141–1164.

[18] M. Katori and H. Tanemura, Noncolliding squared Bessel processes, J. Stat. Phys. 142 (2011), 592–615. arXiv:1008.0144.

[19] W. König and N. O’Connell, Eigenvalues of the Laguerre process as non–colliding squared Bessel processes, Electron. Comm. Probab. 6 (2001), 107–114.

[20] A. B. J. Kuijlaars, A. Martínez–Finkelshtein and F. Wielonsky, Non–intersecting squared Bessel paths and multiple orthogonal polynomials for modified Bessel weights, Comm. Math. Phys. 286 (2009), 217–275.

[21] A. B. J. Kuijlaars, A. Martínez–Finkelshtein and F. Wielonsky, Non–intersecting squared Bessel paths: critical time and double scaling limit, Comm. Math. Phys. 308 (2011), 227–279. arXiv:1011.1278.

[22] NIST Digital Library of Mathematical Functions, https://dlmf.nist.gov/, Release 1.2.8 of 2026-09-15. F. W. J. Olver, A. B. Olde Daalhuis, D. W. Lozier, B. I. Schneider, R. F. Boisvert, C. W. Clark, B. R. Miller, B. V. Saunders, H. S. Cohl and M. A. McClain, eds.

[23] M. Prähofer and H. Spohn, Scale invariance of the PNG droplet and the Airy process, J. Stat. Phys. 108 (2002), 1071–1106.

[24] G. Szegő, Orthogonal Polynomials, 4th edition, American Mathematical Society Colloquium Publications 23, American Mathematical Society, Providence, RI, 1975.

[25] C. A. Tracy and H. Widom, Level–spacing distributions and the Airy kernel, Comm. Math. Phys. 159 (1994), 151–174.

[26] C. A. Tracy and H. Widom, Level spacing distributions and the Bessel kernel, Comm. Math. Phys. 161 (1994), 289–309.

[27] C. A. Tracy and H. Widom, The Pearcey process, Comm. Math. Phys. 263 (2006), 381–400.

[28] G. N. Watson, A Treatise on the Theory of Bessel Functions, 2nd edition, Cambridge University Press, 1944.